\documentclass[11pt]{article}

\usepackage{amsmath, amssymb, amsthm}
\usepackage[margin=1in]{geometry}
\usepackage[
  colorlinks=true,
  linkcolor=blue,
  citecolor=blue,
  urlcolor=blue
]{hyperref}
\usepackage{tikz}

\newtheorem{theorem}{Theorem}
\newtheorem{corollary}{Corollary}[theorem]

\newtheorem{lemma}{Lemma}[section]
\newtheorem{proposition}[lemma]{Proposition}
\newtheorem{conjecture}[lemma]{Conjecture}

\theoremstyle{definition}
\newtheorem{definition}[lemma]{Definition}
\newtheorem{example}[lemma]{Example}
\newtheorem{problem}[lemma]{Problem}

\theoremstyle{remark}
\newtheorem{remark}[lemma]{Remark}

\newcommand{\Ehr}{\operatorname{Ehr}}
\newcommand{\Mag}{\operatorname{Mag}}

\newcommand{\supp}{\operatorname{supp}}
\newcommand{\conv}{\operatorname{conv}}
\newcommand{\Vol}{\operatorname{Vol}}
\newcommand{\des}{\operatorname{des}}
\newcommand{\PF}{\operatorname{PF}}

\title{\textbf{Preorder-Filter Polytopes: Lattice-Point Enumeration, Magic Positivity, and Beyond}}

\author{Warut Thawinrak\thanks{Beijing International Center for Mathematical Research, Beijing, China. E-mail: \texttt{warutthawinrak@gmail.com}}}
\date{}

\begin{document}

\maketitle

\begin{abstract}
We introduce preorder-filter polytopes as a generalization of the preorder polytopes originally defined by Athanasiadis and Chapoton, and investigate their lattice-point enumeration. Building on the author's previous work on type B generalized permutohedra, we establish a lattice-point counting formula that allows us to deduce magic positivity for a subfamily encompassing several important classes of polytopes, including preorder polytopes and Pitman–Stanley polytopes. As a consequence, we obtain the real-rootedness of the $h^*$-polynomials of all polytopes in this subfamily. Moreover, our formula gives rise to a descent interpretation of the $h^*$-polynomials of preorder polytopes, and enables us to settle three conjectures of Athanasiadis and Chapoton. We further demonstrate how this descent interpretation unifies and establishes the real-rootedness of several descent polynomials, including Eulerian polynomials and descent polynomials of parking functions and some generalized parking functions. Finally, we formulate two conjectures on the real-rootedness of $h^*$-polynomials for broader classes of polytopes.
\end{abstract}

\noindent\textbf{Keywords:} preorder polytope, magic positivity, $h^*$-polynomial, real-rootedness, Ehrhart polynomial, descent polynomial

\vspace{0.3in}

\section{Introduction}\label{sec:intro}

In \cite{AC26}, Athanasiadis and Chapoton introduced \emph{preorder polytopes} and formulated several intriguing conjectures that have opened up many promising research directions. These polytopes are known to exhibit rich combinatorial properties and relate to several established combinatorial models. Notably, the author's previous study on the \emph{support enumerators} of \emph{polymatroids} \cite{Thawinrak2026support} demonstrated that preorder polytopes are precisely the polymatroids whose support enumerators are palindromic. The primary motivation for the present study comes from their unresolved conjectures regarding the lattice-point enumeration, magic positivity, and $h^*$-polynomial's real-rootedness of preorder polytopes. In seeking to resolve these conjectures, we discovered that our results extend to a substantially broader class of polytopes.  We present the related literature and key definitions, introduce our generalization, and highlight our main contributions below.

Let $P \subset \mathbb{R}^n$ be a $d$-dimensional integral polytope. Its \emph{Ehrhart polynomial} $\Ehr(P, t)$ is a polynomial of degree $d$ satisfying $\Ehr(P, t) = |tP \cap \mathbb{Z}^n|$ for all $t \in \mathbb{Z}_{\ge 0}$ \cite{Ehrhart1962} where $tP := \{t\mathbf{x} \in \mathbb{R}^n: \mathbf{x} \in P\}$. The \emph{$h^*$-polynomial} of $P$, denoted by $h^*(P, t)$, is the unique polynomial of degree at most $d$ satisfying
\[
\sum_{m \ge 0} \Ehr(P, m) t^m = \frac{h^*(P, t)}{(1 - t)^{d+1}}.
\]
Inspired by the notion of magic positivity introduced by Ferroni and Higashitani~\cite{FH24}, we call a $d$-dimensional integral polytope $P \subseteq \mathbb{R}^n$ \emph{magic positive} if there exist \emph{nonnegative} real numbers $c_0, c_1, \dots, c_d \ge 0$ such that
\begin{equation}\label{eq:magic-expansion}
  \Ehr(P, t) = \sum_{i=0}^d c_i\, t^i (1 + t)^{d - i}.
\end{equation}
The interest in magic positivity stems primarily from a result of Br\"{a}nd\'{e}n's ~\cite[Theorem~4.2]{Bra06} which states that the $h^*$-polynomial of every magic positive polytope has only real roots.

Throughout this paper, we write $[n] := \{1, 2, \dots, n\}$, and let $\mathbf{e}_1, \dots, \mathbf{e}_n$ denote the standard basis of $\mathbb{R}^n$. For each subset $I \subseteq [n]$, we denote by $\Delta_I^0 := \conv(\{\mathbf{0}\} \cup \{\mathbf{e}_k : k \in I\}) \subset \mathbb{R}^n$ its corresponding \emph{simplex}.

A be a \emph{preorder}  $\tau$ on $[n]$ is a reflexive and transitive relation $\preceq_\tau$ on $[n]$. For each $j \in [n]$, let 
$$U(j) := \{k \in [n] : j \preceq_\tau k\}$$ 
be the \emph{principal order filter} of $j$. The \emph{preorder polytope} $Q_\tau \subset \mathbb{R}^n$ is defined as
\begin{equation}\label{eq:intro-Q-tau}
  Q_\tau :=  \Delta_{U(1)}^0 + \cdots + \Delta^0_{U(n)}.
\end{equation}
These polytopes were originally defined by Athanasiadis and Chapoton \cite{AC26} to generalize the notion of \emph{arbor polytopes} in \cite{Chapoton2025Arbors}. Special choices of $\tau$ recover the unit hypercube $[0, 1]^n$, the dilated simplex $n\Delta_{[n]}^0$, composition polytopes~\cite{Athanasiadis2026LatticePoint}, and arbor polytopes~\cite{Chapoton2025Arbors, AXY26}.

A subset $J \subseteq [n]$ is an \emph{order filter} (or an \emph{upward-closed subset}) of $\tau$ if $y \in J$ and $y \preceq_\tau x$ imply $x \in J$. Similarly, a subset $I \subseteq [n]$ is an \emph{order ideal} (or a \emph{downward-closed subset}) of $\tau$ if $y \in I$ and $x \preceq_\tau y$ imply $x \in I$. Let $\mathcal{F}(\tau)$ denote the collection of all nonempty \emph{order filters} of $\tau$. For $\mathbf{u} = (u_1, \dots, u_n) \in \mathbb{R}_{\ge 0}^n$ and $\mathbf{v} = (v_J)_{J \in \mathcal{F}(\tau)} \in \mathbb{R}_{\ge 0}^{\mathcal{F}(\tau)}$, we define the \emph{preorder-filter polytope}
\begin{equation}\label{eq:order-filter-cone}
  Q_\tau(\mathbf{u}, \mathbf{v}) := \sum_{j=1}^n u_j \Delta_{U(j)}^0 + \sum_{J \in \mathcal{F}(\tau)} v_J \Delta_J^0 \subset \mathbb{R}^n
\end{equation}
as a generalization of $\eqref{eq:intro-Q-tau}$. These polytopes form a subfamily of polymatroids ~\cite{edmonds2003submodular,welsh1976}, and can be realized as generalized permutohedra (see, for example,~\cite{thawinrak2025AtoB}). Clearly, when $\mathbf{u} = \mathbf{1} := (1, \dots, 1)$ and $\mathbf{v} = \mathbf{0}$, we recover the preorder polytope $Q_\tau = Q(\mathbf{1}, \mathbf{0})$. Specializing $\tau$ to be the linear chain $1 \preceq_\tau 2 \preceq_\tau \cdots \preceq_\tau n$ and setting $\mathbf{v} =\mathbf{0}$ recover the Pitman--Stanley polytopes~\cite{SP02}
\begin{equation}\label{eq:Pitman-Stanley-polytopes}
   \Pi_n(\boldsymbol{u}) := \{ \boldsymbol{x} \in \mathbb{R}_{\ge 0}^n : x_1 + \cdots + x_k \le u_1 + \cdots + u_k \text{\ for\ } k = 1, \ldots, n \} = Q_\tau(\mathbf{u},\mathbf{0}).
\end{equation}

Magic positivity does not hold for general preorder-filter polytopes. The standard simplices $\Delta^0_{[n]} = \Pi_n(1,0,\dots,0)$, $n \ge 2$, are the simplest examples where magic positivity fails (see Remark \ref{rem:simplex-not-magic}). Our first main result establishes that magic positivity, however, holds for the preorder-filter polytopes $Q(\mathbf{1}, \mathbf{v}) = Q_\tau + \sum_{J \in \mathcal{F}(\tau)} v_J \Delta_J^0$ which encompass several known classes of polytopes.

\begin{theorem}[Magic Positivity for $Q_\tau(\mathbf{1}, \mathbf{v})$]\label{thm:main-cone}
  Let $\tau$ be any preorder on $[n]$, and let $\mathbf{v} = (v_J)_{J \in \mathcal{F}(\tau)} \in \mathbb{Z}_{\ge 0}^{\mathcal{F}(\tau)}$ be any vector of nonnegative integers. Then the polytope $Q_\tau(\mathbf{1}, \mathbf{v})$ is magic positive. 
\end{theorem}

Combining Theorem~\ref{thm:main-cone} with Br\"and\'en's theorem~\cite[Theorem~4.2]{Bra06} immediately establishes real-rootedness, log-concavity, and unimodality of the corresponding $h^*$-polynomials.

\begin{corollary}\label{cor:real-rooted}
  For every preorder $\tau$ on $[n]$ and every $\mathbf{v} \in \mathbb{Z}_{\ge 0}^{\mathcal{F}(\tau)}$, the $h^*$-polynomial $h^*(Q_\tau(\mathbf{1}, \mathbf{v}), t)$ is real-rooted with log-concave and unimodal coefficients.
\end{corollary}

Specializing Theorem~\ref{thm:main-cone} by setting $\mathbf{v} = \mathbf{0}$ and applying Corollary \ref{cor:real-rooted}, we obtain the following properties of preorder polytopes, which in turn resolves a conjecture of Athanasiadis and Chapoton~\cite[Conjecture~4.8]{AC26}.

\begin{corollary}\label{cor:magic-positivity-reorder-polytopes}
  For every preorder $\tau$ on $[n]$, the preoder polytope $Q_\tau$ is magic positive and its $h^*$-polynomial is real-rooted with log-concave and unimodal coefficients.
\end{corollary}

Moreover, specializing Theorem~\ref{thm:main-cone} to the antichain preorder on $[n]$ and applying Corollary \ref{cor:real-rooted} establishes the same properties for the \emph{cube-augmented polytopes} $P_G(\mathbf{y}) + [0,1]^n$ (see Section \ref{sec:Minkowski-sums-preorder-polytopes} for the definition of $P_G(\mathbf{y})$).

\begin{corollary}\label{cor:cube-augmented}
  Let $G$ be any bipartite graph on $m$ left and $n$ right vertices. Then, for every $\mathbf{y} = (y_1, \dots, y_m) \in \mathbb{Z}_{\ge 0}^m$, the cube-augmented polytope $P_G(\mathbf{y}) + [0, 1]^n$ is magic positive and its $h^*$-polynomial is real-rooted with log-concave and unimodal coefficients.
\end{corollary}

We note that extensive computational evidence suggests that magic positivity may extend to an even broader class of polytopes. Moreover, even when magic positivity fails, the real-rootedness of the $h^*$-polynomial appears to hold for all integral polymatroids. We discuss these observations and related open problems in greater detail in Section \ref{sec:open}.

Our second main result (Theorem~\ref{thm:cone-reciprocity}) is a general lattice-point counting formula for $Q_\tau(\mathbf{u}, \mathbf{v})$, which serves as the cornerstone for several key developments in this paper, including Theorem~\ref{thm:main-cone}. As an immediate consequence, we derive a multivariate reciprocity law (Corollary~\ref{cor:reciprocity-preorder-filter-polytopes}) for $Q_\tau(\mathbf{u}, \mathbf{v})$, thereby settling a conjecture of Athanasiadis and Chapoton~\cite[Conjecture~7.2]{AC26}. Furthermore, this formula enables us to establish our third main result---a descent interpretation of the $h^*$-polynomials of preorder polytopes, and thereby resolve yet another conjecture of Athanasiadis and Chapoton~\cite[Conjecture~4.4]{AC26}. To state the result, we first define a \emph{$\tau$-parking function} to be an n-tuple $\sigma = (\sigma_1,\dots, \sigma_n) \in [n]^n$ such that 
\[\#\{1 \le r \le n : \sigma_r \in I\} \ge |I| \text{ for every order ideal } I \text{ of } \tau,\]
i.e., for every order ideal $I$ of $\tau$, the elements of $I$ appear at least $|I|$ times in $\sigma.$ We denote by $\mathcal{W}_\tau$ the set of all $\tau$-parking functions.

\begin{theorem}[Descent interpretation of $h^*$-polynomials of preorder polytopes]\label{thm:descent}
  For every preorder $\tau$ on $[n]$, the $h^*$-polynomial of the preorder polytope $Q_\tau$ is given by
  \begin{equation}\label{eq:thm-descent}
    h^*(Q_\tau, t) = \sum_{\sigma \in \mathcal{W}_\tau} t^{n - 1 - \des(\sigma)},
  \end{equation}
  where $\des(\sigma) := \#\{1 \le r \le n - 1 : \sigma_r > \sigma_{r + 1}\}$.
\end{theorem}

Theorem~\ref{thm:descent} and Corollary~\ref{cor:magic-positivity-reorder-polytopes} together unify and prove real-rootedness simultaneously for a wide array of descent polynomials across combinatorics, including classical Eulerian polynomials, descent polynomials of classical~\cite{CruzEtAl2024,Schumacher2018} and some $\mathbf{u}$-parking functions ~\cite{KungYan2003}, and tree-parking (arbor) descent polynomials~\cite{AXY26, Panholzer2021ParkingFunctionVarieties}.

\section{Preliminaries}\label{sec:prelim}

In this section, we provide an overview of the relevant background and existing results that are essential for establishing our main results in the subsequent sections.

\subsection{Ehrhart Theory, Magic Positivity, and Real-Rootedness}\label{sec:Ehrhart-magic-positivity}

Let $P \subset \mathbb{R}^n$ be an $d$-dimensional integral polytope. For any given integer $t \ge 0$, the \emph{$t^{\mathrm{th}}$-dilation} of $P$ is the set $tP := \{t\mathbf{x} \in \mathbb{R}^n : \mathbf{x} \in P\}$. A fundamental result of Ehrhart theory \cite{Ehrhart1962} establishes that the function $\Ehr(P,t) := |tP\cap \mathbb{Z}^n|$ is a polynomial in $t\in\mathbb{Z}_{\geq 0}$ of degree equal to $\dim(P)$, the dimension of $P$. We call $\Ehr(P,t)$ the \emph{Ehrhart polynomial} of $P$. It encodes several combinatorial and geometric properties of $P$. For instance, the leading coefficient of $\Ehr(P,t)$ equals $\Vol(P)$, the volume of $P$ with respect to the lattice in $\mathrm{aff}(P)$ the affine span of $P.$ By Ehrhart--Macdonald reciprocity \cite[Theorem 4.1]{BeckRobins2015}, the valuation $|\Ehr(P, -t)|$ equals the number of lattice points in the (relative) interior of $tP$, for all integers $t \ge 1$. We refer the reader to \cite{BeckRobins2015} and \cite{Barvinok2008} for a more detail discussion of Ehrhart polynomials and their connections to other combinatorial objects.

Expressing $\Ehr(P,t)$ in the basis $\{\binom{t+d-i}{d}\}_{0 \le i \le d}$ gives
\begin{align}\label{eq:h-polynomial-Ehrhart-Polynomial}
    \Ehr(P,t) = h^*_0\binom{t+d}{d} + h^*_1\binom{t+d-1}{d} + \cdots + h^*_d\binom{t}{d}
\end{align}
for some real numbers $h^*_0, \dots, h^*_d.$ A result of Stanley \cite{Stanley1980} asserts that these coefficients are in fact nonnegative integers. We call 
\[h^*(P,t):= h^*_0 + h^*_1t + \cdots + h_d^*t^d\]
the \emph{$h^*$-polynomial} of $P$. Thus, $h^*(P,z)$ is a polynomial of degree at most $d$ with nonnegative integral coefficients. Equivalently, $h^*(P,t)$ is the polynomial satisfying the relation
\[\sum_{m \geq 0}|mP\cap \mathbb{Z}^n|t^m = \sum_{m \geq 0}\Ehr(P,m)t^m = \frac{h^*_P(t)}{(1-t)^{\dim(P)+1}}.\] Since the leading coefficient $\Ehr(P,t)$ equals $\Vol(P)$, we have $h^*_0 + h^*_1 + \cdots + h^*_d = d!\Vol(P).$ 
 
On the other hand, one can use the basis $\{t^i(1+t)^{d-i}\}_{0 \le i \le d}$ to write $\Ehr(P, t)$ as 
\begin{equation}\label{eq:magic-Ehrhart}
    \Ehr(P, t)= \sum_{i=0}^d c_i\, t^i (1 + t)^{d - i}
\end{equation}
for some rational numbers $c_0, \dots, c_d.$ The \emph{magic generating polynomial} of $P$ is then defined to be
\begin{equation}\label{eq:C-tau-def}
    \Mag(P,w):= c_0+c_1w+\cdots + c_dw^d.
\end{equation}
We say that $P$ is \emph{magic positive} if the coefficients $c_i$ are nonnegative for all $0\le i \le n.$ Substituting $t = \frac{w}{1 - w}$ in \eqref{eq:magic-Ehrhart}, it is straight forward to verify that $\Mag(P,w) = (1 - w)^n \Ehr\!\left(P, \frac{w}{1 - w}\right).$

If $P$ is magic positive, then $P$ is \emph{Ehrhart positive}, i.e., $\Ehr(P,t)$ has only strictly positive coefficients (see the survey \cite{Liu2019} by Liu on Ehrhart positivity). Moreover, Br\"and\'en's theory of linear transformations preserving real-rootedness~\cite[Theorem~4.2]{Bra06} together with Newton inequalities (see, for instance, ~\cite[Chapter 2]{HardyLittlewoodPolya1952}) establish the following properties of the $h^*$-polynomial of $P$.

\begin{lemma}[~\cite{Bra06}, ~\cite{HardyLittlewoodPolya1952}]\label{lem:branden}
  Let $P \subset \mathbb{R}^n$ be an integral polytope. If $P$ is magic positive, then its $h^*$-polynomial $h^*(P, t)$ has only real (nonpositive) roots. Moreover, if $h^*(P, t) := h^*_0+h^*_1t+\cdots + h^*_dt^d$ is a polynomial of degree $d$, then its coefficients is unimodal and ultra log-concave, i.e.,
  \[\left(\frac{h^*_k}{\binom{d}{k}}\right)^2 \ge \frac{h^*_{k+1}\cdot h^*_{k-1}}{\binom{d}{k+1}\binom{d}{k-1}}\]
  for all $1 \leq k < d.$
\end{lemma}

\subsection{Minkowski sums of simplices and preorder polytopes}\label{sec:Minkowski-sums-preorder-polytopes}

Let $G=(L\sqcup R,E)$ be a bipartite graph on $m$ left vertices $\ell_1, \dots, \ell_m$ and $n$ right vertices $r_1, \dots, r_n$, and $E$ be its set of edges. For $j\in[m]$, we define
\begin{equation}
I_j:=\{i\in[n] : \ell_j\text{ is adjacent to }r_i\}
\label{eq:Ij}
\end{equation}
to be the set of (the indices of) the neighbors of $\ell_j.$ For $\mathbf{y} \in \mathbb{R}_{\ge 0}^m$, we define the polytope
\begin{equation}\label{eq:P_G}
  P_G(\mathbf{y}) := \sum_{i=1}^m y_i \Delta_{I_i}^0 \subset \mathbb{R}^n \quad \qquad \text{and} \qquad P_G := P_G(1, \dots, 1) = \sum_{i=1}^m \Delta_{I_i}^0.
\end{equation}

\begin{remark}
    The family of all polytopes defined in \eqref{eq:P_G} is the same as the family of all preorder-filter polytopes. We introduce preorder-filter polytopes (instead of using $P_G(\mathbf{y})$) because they are more suitable for studying magic positivity. 
\end{remark}

The following notion of a \emph{draconian sequence}, which differs slightly from Postnikov's original definition~\cite{Pos09}, plays a crucial role in the lattice-point enumeration of these polytopes.

\begin{definition}\label{def:draconion-sequence}
A sequence $\mathbf{a}:=(a_1,\ldots,a_m)$ of nonnegative integers is a \emph{$G$-draconian sequence} if for every nonempty subset $A\subset[m]$,
\begin{equation}\label{eq:draconian-inequality}
\sum_{i\in A}a_i\le \left|\bigcup_{i\in A}I_i\right|.
\end{equation}
The set of all $G$-draconian sequences is denoted by $D(G)$. We further define
 \begin{align}
     \overline{D(G)} &:= \{\mathbf{a} \in D(G) : a_1+\cdots +a_m= n\} \quad \text{ and } \quad
     \overline{D(G)}_{\ge 1} :=\overline{D(G)}\cap\mathbb{Z}^{m}_{\ge 1}.
 \end{align}
\end{definition}

$G$-draconian sequences and Minkowski sum of simplices are related as shown in the next lemma.
\begin{lemma}[\cite{Pos09}]\label{lem:P_G-D(G)}
Let $G^*$ denote the bipartite graph obtained by swapping the left and right sets of vertices of $G$. Then
$D(G) = P_{G^*}\cap \mathbb{Z}^m.$
\end{lemma}

Postnikov's prominent work on generalized permutohedra in \cite{Pos09} provides the following formula for the number of lattice points in $P_G(\mathbf{y}).$

\begin{lemma}[{\cite[Theorem~11.3]{Pos09}}]\label{lem:postnikov}
  For any bipartite graph $G$ on $m$ left and $n$ right vertices and any $\mathbf{y} \in \mathbb{Z}_{\ge 0}^m$,
  \begin{equation}\label{eq:prelim-postnikov}
    \big|P_G(\mathbf{y}) \cap \mathbb{Z}^n\big| = \sum_{\mathbf{a} \in D(G)} \prod_{i = 1}^m \binom{y_i + a_i - 1}{a_i}.
  \end{equation}
\end{lemma}

\begin{definition}\label{def:augmented-G}
    Given a bipartite graph $G$  on $m$ left and $n$ right vertices, the \emph{augmented bipartite graph} $G^+$ of $G$ is defined to be the graph obtained by adjoining the left vertices $\ell'_1,\ldots,\ell'_n$ and the edges $(\ell'_i,r_i)$ to $G$ for all $i \in [n]$.
\end{definition}
We write an element of the set $D(G^+) \subset \mathbb{Z}^{m+n}_{\geq 0}$ as  $(\boldsymbol{\delta}, \mathbf{a}) :=(\delta_1, \dots, \delta_n, a_1, \dots, a_m).$ The author's work on counting lattice points in type B generalized permutohedra \cite{thawinrak2025AtoB} gives the following alternative formula for the number of lattice points in $P_G(\mathbf{y})$ in terms of $\overline{D(G^+)}$.

\begin{lemma}[{~\cite[Corollary~4.1]{thawinrak2025AtoB}}]\label{lem:aug-formula}
  For any bipartite graph $G$ on $m$ left and $n$ right vertices and any $\mathbf{y} \in \mathbb{Z}_{\ge 0}^m$,
  \begin{equation}\label{eq:prelim-aug}
    \big|P_G(\mathbf{y}) \cap \mathbb{Z}^n\big| = \sum_{(\boldsymbol{\delta}, \mathbf{a}) \in \overline{D(G^+)}} \prod_{i=1}^m \binom{y_i}{a_i}.
  \end{equation}
\end{lemma}

\begin{figure}[htbp]
    \centering
    \begin{tikzpicture}[
        scale=0.95,
        every node/.style={transform shape},
        pnode/.style={circle, draw=black, line width=0.9pt, minimum size=7.2mm, inner sep=1pt},
        pnodewide/.style={circle, draw=black, line width=0.9pt, minimum size=9.2mm, inner sep=1pt}
    ]
        \node[pnodewide] (n13) at (0, 1.0) {$1,3$};
        \node[pnode]     (n2)  at (1.9, 1.0) {$2$};
        \node[pnode]     (n5)  at (0, 2.9) {$5$};
        \node[pnode]     (n4)  at (1.9, 2.9) {$4$};

        \draw[line width=0.6pt] (n13) -- (n5);
        \draw[line width=0.6pt] (n2)  -- (n5);
        \draw[line width=0.6pt] (n2)  -- (n4);

        \node[font=\Large] at (0.95, -0.22) {$\tau$};

        \foreach \i in {1,...,5} {
            \pgfmathsetmacro{\y}{5 - \i}
            \coordinate (l\i) at (5.2, \y);
            \coordinate (r\i) at (8.2, \y);
        }

        \draw[line width=0.9pt]
            (l1) -- (r1)
            (l1) -- (r3)
            (l1) -- (r5)
            (l2) -- (r2)
            (l2) -- (r4)
            (l2) -- (r5)
            (l3) -- (r1)
            (l3) -- (r3)
            (l3) -- (r5)
            (l4) -- (r4)
            (l5) -- (r5);

        \foreach \i in {1,...,5} {
            \fill[blue] (l\i) circle (2.4pt);
            \fill[red] (r\i) circle (2.4pt);
            \node[left=4pt,  font=\large] at (l\i) {$\ell_{\i}$};
            \node[right=4pt, font=\large] at (r\i) {$r_{\i}$};
        }

        \node[font=\Large] at (6.7, -0.62) {$G_{\tau}$};
    \end{tikzpicture}
    \caption{The Hasse diagram of a preorder $\tau$ on $[5]$ and its associated bipartite graph $G_\tau$.}\label{fig:tau-G-tau}
\end{figure}
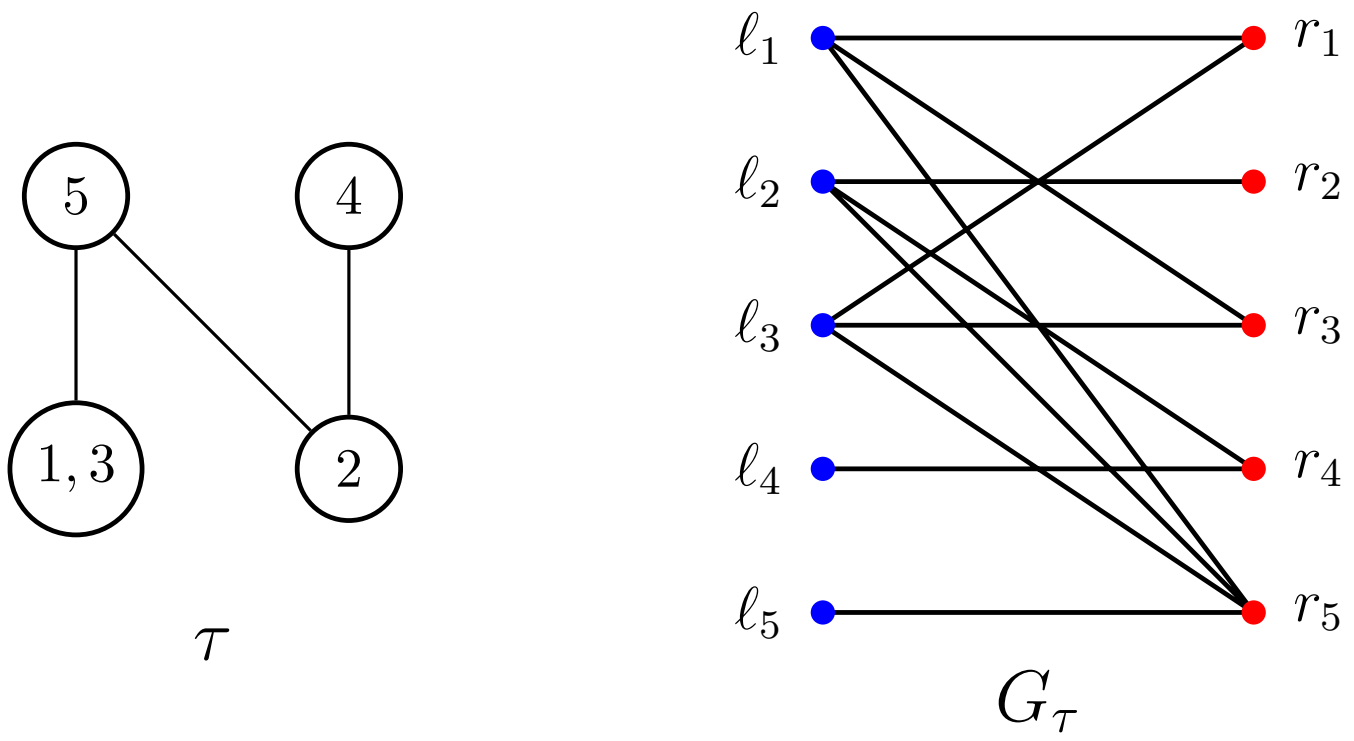

A \emph{preorder} $\tau$ on $[n]$ is a relation $\preceq_\tau$ on $[n]$ that is \emph{reflexive} and \emph{transitive}, i.e., $x \preceq_\tau x$ for all $x \in [n]$, and $x \preceq_\tau z$ whenever $x \preceq_\tau y$ and $y \preceq_\tau z$ for some $x,y,z \in [n]$. When $x \preceq_\tau y$ and $y \preceq_\tau x$, we say that $x$ and $y$ are \emph{equivalent}, since this indeed defines an equivalence relation on $[n]$. A \emph{poset} (partially ordered set) on $[n]$ is a preorder that is also \emph{antisymmetric}, i.e., if $x \preceq y$ and $y \preceq x$, then $x = y.$ The \emph{dual} preorder $\tau^*$ of $\tau$ is the preorder on $[n]$ such that $x \preceq_{\tau^*} y$ if and only if $y \preceq_{\tau} x.$

Given a preorder $\tau$ on $[n]$, we associate the bipartite graph $G_\tau$ on $n$ left vertices $\ell_1, \dots, \ell_n$ and $n$ right vertices $r_1, \dots, r_n$ whose edges are $(\ell_i,r_j)$ for all $i,j \in [n]$ such that $i \preceq_\tau j$ in $\tau.$ See Figure~\ref{fig:tau-G-tau} for an example of the Hasse diagram of a preorder $\tau$ and the bipartite graph $G_\tau.$ Then, the preorder polytope $Q_\tau$ defined in \eqref{eq:intro-Q-tau} can be equivalently given by
 \[Q_\tau = P_{G_\tau} = \left\{ \mathbf{x} \in \mathbb{R}_{\ge 0}^n : \sum_{k \in I} x_k \le |I| \text{ for every order ideal } I \text{ of } \tau \right\}. \]
Since $(G_\tau)^* = G_{\tau^*}$, Lemma \ref{lem:P_G-D(G)} gives $D(G_\tau) = P_{({G_\tau})^*}\cap \mathbb{Z}^n = P_{G_{\tau^*}}\cap \mathbb{Z}^n.$ Note that the reflexivity of $\tau$ implies that $Q_{\tau}$ contains $\mathbf{e}_1, \dots,\mathbf{e}_n$ and $\mathbf{1} := (1,\dots, 1).$ Thus, for every preorder $\tau$ on $[n]$, the preorder polytope $Q_{\tau}$ is $n$-dimensional. 

Athanasiadis and Chapoton formulated the following three conjectures.

\begin{conjecture}[Conjecture~4.4 of~\cite{AC26}]\label{conj:descent-formula}
    For every preorder $\tau$ on $[n]$, the $h^*$-polynomial of $Q_\tau$ is given by $h^*(Q_\tau, t) = \sum_{\sigma \in \mathcal{W}_\tau} t^{n - 1 - \des(\sigma)}$ where $\mathcal{W}_\tau$ is the set of all $\tau$-parking functions.
\end{conjecture}

For integers $u, v \ge 0$, let $\mathcal{E}_\tau(u, v) := |(uQ_\tau + v\Delta_{[n]}^0) \cap \mathbb{Z}^n|$ be the lattice-point enumerator of the polytope $uQ_\tau + v\Delta_{[n]}^0$. 
\begin{conjecture}[Conjecture~7.2 of~\cite{AC26}]\label{conj:double-Ehrhart-recipocity} For every preorder $\tau$ on $[n]$, we have
\begin{equation}\label{eq:double-Ehrhart-polynomial}
    \mathcal{E}_\tau(-u, -v) = (-1)^n \mathcal{E}_\tau(u - 1, v - 1).
\end{equation}
\end{conjecture}

\begin{conjecture}[Conjecture~4.8 of~\cite{AC26}]\label{conj:magic-positivity-preorder-polytopes}
    For every preorder $\tau$, the preorder polytope $Q_\tau$ is magic positive (and hence $h^*(Q_\tau, t)$ is real-rooted).
\end{conjecture}

\section{Counting lattice points in preorder-filter polytopes}\label{sec:counting}

In this section, we derive an explicit lattice-point formula and a multivariate reciprocity law for the preorder-filter polytope $Q_\tau(\mathbf{u}, \mathbf{v})$, show how they resolve Conjecture~\ref{conj:double-Ehrhart-recipocity} , and prove the descent interpretation in Theorem~\ref{thm:descent} (hence resolve Conjecture~\ref{conj:descent-formula}).

\begin{definition}\label{def:G-draconian-graph}
Let $G$ be a bipartite graph. A subgraph $T$ of $G$ is called a \emph{$G$-draconian graph} if it has the same vertex sets as $G$ and every right vertex has degree at most one. 
\end{definition}

 The next lemma, which is an immediate consequence of \cite[Proposition 14.12]{Pos09}, gives a characterization of $G$-draconian sequences using $G$-draconian graphs. We omit its proof and refer the reader to \cite[Proposition 14.12]{Pos09} for its derivation.
\begin{lemma}\label{lem:G-draconian-graph-sequence}
     Let $G$ be a bipartite graph on $m$ left vertices $\ell_1, \dots, \ell_m$. A vector $\mathbf{a} \in \mathbb{Z}^m_{\geq 0}$ is a $G$-draconian sequence if and only if there exists a $G$-draconian graph $T$ such that $\deg_T(\ell_i) = a_i$ for all $i \in [m]$, i.e., the \emph{left-degree sequence} $(\deg_T(\ell_1), \dots, \deg_T(\ell_m))$ of $T$ equals $\mathbf{a}.$
\end{lemma}

Such a vector $\mathbf{a}$ in Lemma \ref{lem:G-draconian-graph-sequence} is said to be \emph{represented} by the $G$-draconian graph $T$.

\begin{definition}\label{def:widehat_G_tau}
    Let $\widehat{G}_\tau$ be the bipartite graph on left vertex set $\{\ell_x : x \in [n] \sqcup \mathcal{F}(\tau)\}$ and right vertex set $\{r_1,\dots, r_n\}$, where for each $j \in [n]$ the left vertex $\ell_j$ has neighborhood $U(j)$, and for each $J \in \mathcal{F}(\tau)$ the left vertex $\ell_J$ has neighborhood $J$. 
\end{definition}

By definition, we have $Q_\tau(\mathbf{u}, \mathbf{v}) = P_{\widehat{G}_\tau}(\mathbf{u}, \mathbf{v})$. The following lemma characterizes $D(\widehat{G}_\tau)$-sequences in $\overline{D(\widehat{G}_\tau)}$ in terms of $D(\widehat{G}_\tau)$-draconian graphs. Note that whenever convenient, we write $|\mathbf{x}|$ for the sum $x_1 +\cdots + x_n$ of the coordinates of $\mathbf{x} \in \mathbb{R}^n$.

\begin{lemma}\label{lem:cone-aug-draconian}
  Let $\tau$ be a preorder on $[n]$. A pair $(\mathbf{a}, \mathbf{b}) \in \mathbb{Z}_{\ge 0}^n \times \mathbb{Z}_{\ge 0}^{\mathcal{F}(\tau)}$ with $|\mathbf{a}| + |\mathbf{b}| = n$ belongs to $\overline{D(\widehat{G}_\tau)}$ if and only if there exists a $\widehat{G}_\tau$-draconian graph $T$ having the following properties:
  \begin{enumerate}
    \item\label{itm:degrees} $\deg_T(\ell_x) = a_x$ for all $x \in [n]$, $\deg_T(\ell_J) = b_J$ for all $J \in \mathcal{F}(\tau)$, and $\deg_T(r_z) = 1$ for all $z \in [n]$.
    \item\label{itm:diagonal-edges} $(\ell_x, r_x) \in E(T)$ for every $x \in \supp(\mathbf{a})$.
  \end{enumerate}
\end{lemma}

\begin{proof}
  \emph{($\Longleftarrow$):} If such a $\widehat{G}_\tau$-draconian graph $T$ exists, then $(\mathbf{a}, \mathbf{b}) \in \overline{D(\widehat{G}_\tau)}$ immediately by Lemma~\ref{lem:G-draconian-graph-sequence}.

  \medskip
  \noindent\emph{($\Longrightarrow$):} Suppose $(\mathbf{a}, \mathbf{b}) \in \overline{D(\widehat{G}_\tau)}$ with $|\mathbf{a}| + |\mathbf{b}| = n$. By Lemma~\ref{lem:G-draconian-graph-sequence}, there exists a $\widehat{G}_\tau$-draconian graph $T$ with $\deg_T(\ell_x) = a_x$ ($x \in [n]$) and $\deg_T(\ell_J) = b_J$ ($J \in \mathcal{F}(\tau)$). Since $\sum_{z=1}^n \deg_T(r_z) = |\mathbf{a}| + |\mathbf{b}| = n$ and $\deg_T(r_z) \le 1$ for all $z \in [n]$, every right vertex $r_z$ satisfies $\deg_T(r_z) = 1$, so~(\ref{itm:degrees}) holds.

  Among all $\widehat{G}_\tau$-draconian graphs satisfying~(\ref{itm:degrees}), choose $T$ so as to maximize $\#\{x \in \supp(\mathbf{a}) : (\ell_x, r_x) \in E(T)\}$. Suppose for contradiction that $(\ell_{x_0}, r_{x_0}) \notin E(T)$ for some $x_0 \in \supp(\mathbf{a})$. Since $\deg_T(\ell_{x_0}) = a_{x_0} \ge 1$, there exists $x_1 \in [n] \setminus \{x_0\}$ with $(\ell_{x_0}, r_{x_1}) \in E(T)$, hence $x_0 \le_\tau x_1$. Since $\deg_T(r_{x_0}) = 1$, there is a unique left vertex $u \in L \setminus \{\ell_{x_0}\}$ with $(u, r_{x_0}) \in E(T)$. Observe that $(u, r_{x_1}) \in E(\widehat{G}_\tau)$:
  \begin{itemize}
    \item if $u = \ell_y$ ($y \in [n] \setminus \{x_0\}$), then $y \le_\tau x_0 \le_\tau x_1$, so $y \le_\tau x_1$ by transitivity of $\tau$;
    \item if $u = \ell_J$ ($J \in \mathcal{F}(\tau)$), then $x_0 \in J$ and $x_0 \le_\tau x_1$, so $x_1 \in J$ because $J$ is an order filter of $\tau$.
  \end{itemize}
  Furthermore, $(\ell_{x_0}, r_{x_0}) \in E(\widehat{G}_\tau)$ by reflexivity of $\tau$, and $(u, r_{x_1}) \notin E(T)$ because $\deg_T(r_{x_1}) = 1$ with unique neighbor $\ell_{x_0} \neq u$. Consequently, setting
  \[
    E(T') := \big(E(T) \setminus \{(u, r_{x_0}), (\ell_{x_0}, r_{x_1})\}\big) \cup \{(\ell_{x_0}, r_{x_0}), (u, r_{x_1})\}
  \]
  defines a $\widehat{G}_\tau$-draconian graph $T'$ with the exact same degree at every vertex of $L \sqcup R$. Since neither deleted edge has the form $(\ell_x, r_x)$ (as $u \neq \ell_{x_0}$ and $x_1 \neq x_0$) while $(\ell_{x_0}, r_{x_0}) \in E(T')$, this contradicts the choice of $T$. Hence~(\ref{itm:diagonal-edges}) holds.
\end{proof}

\begin{remark}[Specialization to $G_\tau$]\label{rem:idempotent-special}
  Setting $\mathbf{b} = \mathbf{0}$ in Lemma~\ref{lem:cone-aug-draconian} shows that $\mathbf{a} \in \mathbb{Z}_{\ge 0}^n$ with $|\mathbf{a}| = n$ belongs to $\overline{D(G_\tau)}$ if and only if there exists a $G_\tau$-draconian graph $T$ with $\deg_T(\ell_x) = a_x$ and $\deg_T(r_x) = 1$ for all $x \in [n]$ such that $(\ell_x, r_x) \in E(T)$ whenever $a_x \ge 1$.
\end{remark}

Let $\widehat{G}_\tau^{+}$ be its augmented bipartite graph of $\widehat{G}_\tau$, obtained by adjoining left vertices $\{l'_j\}_{j=1}^n$ where $l'_j$ is connected solely to $r_j$. The following key lemma bridges $\overline{D(\widehat{G}_\tau)}$ and $\overline{D(\widehat{G}^+_\tau)}$.

\begin{lemma}\label{lem:draconian-shift}
  Let $\tau$ be a preorder on $[n]$. Then
  \[
    \overline{D(\widehat{G}^+_\tau)} = \big\{(\boldsymbol{\delta}, \mathbf{d}, \mathbf{b}) \in \{0, 1\}^n \times \mathbb{Z}_{\ge 0}^n \times \mathbb{Z}_{\ge 0}^{\mathcal{F}(\tau)} : (\mathbf{d} + \boldsymbol{\delta}, \mathbf{b}) \in \overline{D(\widehat{G}_\tau)}\big\}.
  \]
\end{lemma}

\begin{proof}
Since $|\boldsymbol{\delta}| + |\mathbf{d}| + |\mathbf{b}| = |\mathbf{d} + \boldsymbol{\delta}| + |\mathbf{b}| = n$, every right vertex $r_z$ has degree~$1$ in any representing draconian graph.

  \medskip
  \noindent\emph{($\subseteq$):} Let $(\boldsymbol{\delta}, \mathbf{d}, \mathbf{b}) \in \overline{D(\widehat{G}^+_\tau)}$ be represented by a $\widehat{G}^+_\tau$-draconian graph $T^+$ (Lemma~\ref{lem:G-draconian-graph-sequence}). Since $\ell'_z$ is adjacent only to $r_z$, we have $\delta_z = \deg_{T^+}(\ell'_z) \in \{0, 1\}$. Replacing each edge $(\ell'_z, r_z) \in E(T^+)$ (where $\delta_z = 1$) by $(\ell_z, r_z) \in E(\widehat{G}_\tau)$ (using reflexivity $z \le_\tau z$, with no multi-edge created since $\deg_{T^+}(r_z) = 1$) and deleting $\{\ell'_z : z \in [n]\}$ produces a $\widehat{G}_\tau$-draconian graph $T$ with left-degree sequence $(\mathbf{d} + \boldsymbol{\delta}, \mathbf{b})$. Hence $(\mathbf{d} + \boldsymbol{\delta}, \mathbf{b}) \in \overline{D(\widehat{G}_\tau)}$.

  \medskip
  \noindent\emph{($\supseteq$):} Conversely, suppose $\boldsymbol{\delta} \in \{0, 1\}^n$ and $(\mathbf{d} + \boldsymbol{\delta}, \mathbf{b}) \in \overline{D(\widehat{G}_\tau)}$. By Lemma~\ref{lem:cone-aug-draconian}, $(\mathbf{d} + \boldsymbol{\delta}, \mathbf{b})$ is represented by a $\widehat{G}_\tau$-draconian graph $T$ containing $(\ell_x, r_x)$ for every $x \in \supp(\mathbf{d} + \boldsymbol{\delta})$. In particular, every $z \in [n]$ with $\delta_z = 1$ has $d_z + \delta_z \ge 1$ and hence $(\ell_z, r_z) \in E(T)$. Adjoining $\{\ell'_z : z \in [n]\}$ and replacing $(\ell_z, r_z)$ by $(\ell'_z, r_z)$ for each $z$ with $\delta_z = 1$ yields a $\widehat{G}^+_\tau$-draconian graph $T^+$ with left degrees $(\boldsymbol{\delta}, \mathbf{d}, \mathbf{b})$, so $(\boldsymbol{\delta}, \mathbf{d}, \mathbf{b}) \in \overline{D(\widehat{G}^+_\tau)}$.
\end{proof}

Together with Lemma \ref{lem:aug-formula}, Lemma \ref{lem:draconian-shift} gives one of our main results---a formula for counting lattice points in $Q_\tau(\mathbf{u}, \mathbf{v})$.

\begin{theorem}[Lattice-Point Enumeration for $Q_\tau(\mathbf{u}, \mathbf{v})$]\label{thm:cone-reciprocity}
Let $\tau$ be any preorder on $[n]$, and denote by $\mathcal{F}(\tau)$ set of all nonempty order filters of $\tau$. For all $\mathbf{u} = (u_1, \dots, u_n) \in \mathbb{Z}_{\ge 0}^n$ and $\mathbf{v} = (v_J)_{J \in \mathcal{F}(\tau)} \in \mathbb{Z}_{\ge 0}^{\mathcal{F}(\tau)}$, the lattice-point enumerator $\mathcal{E}_\tau(\mathbf{u}, \mathbf{v}) := |Q_\tau(\mathbf{u}, \mathbf{v}) \cap \mathbb{Z}^n|$ is the polynomial
\begin{equation}\label{eq:cone-lattice-points}
\mathcal{E}_\tau(\mathbf{u}, \mathbf{v}) = \sum_{(\mathbf{a}, \mathbf{b}) \in \overline{D(\widehat{G}_\tau)}} \left( \prod_{j=1}^n \binom{u_j + 1}{a_j} \prod_{J \in \mathcal{F}(\tau)} \binom{v_J}{b_J} \right).
  \end{equation}
\end{theorem}

\begin{proof}
  Applying Lemma~\ref{lem:aug-formula} to $Q_\tau(\mathbf{u}, \mathbf{v}) = P_{\widehat{G}_\tau}(\mathbf{u}, \mathbf{v})$, we obtain
\begin{align*}
\mathcal{E}_\tau(\mathbf{u}, \mathbf{v})
    &= \sum_{(\boldsymbol{\delta},\mathbf{d}, \mathbf{b}) \in \overline{D(\widehat{G}^+_\tau)}} \prod_{j=1}^n \binom{u_j}{d_j} \prod_{J \in \mathcal{F}(\tau)} \binom{v_J}{b_J}.
  \end{align*}
  
 Using Lemma~\ref{lem:draconian-shift} to substitute $\mathbf{a} = \mathbf{d} + \boldsymbol{\delta}$, Pascal's identity $\binom{u_j}{a_j} + \binom{u_j}{a_j - 1} = \binom{u_j + 1}{a_j}$ (with $\binom{u_j}{-1} = 0$) factorizes the sum over $\boldsymbol{\delta} \in \{0, 1\}^n$ and gives
  \begin{align*}
    \mathcal{E}_\tau(\mathbf{u}, \mathbf{v})
    &= \sum_{(\mathbf{a}, \mathbf{b}) \in \overline{D(\widehat{G}_\tau)}} \left( \sum_{\boldsymbol{\delta} \in \{0, 1\}^n} \prod_{j=1}^n \binom{u_j}{a_j - \delta_j} \right) \left( \prod_{J \in \mathcal{F}(\tau)} \binom{v_J}{b_J} \right) \\
    &= \sum_{(\mathbf{a}, \mathbf{b}) \in \overline{D(\widehat{G}_\tau)}} \left( \prod_{j=1}^n \binom{u_j + 1}{a_j} \prod_{J \in \mathcal{F}(\tau)} \binom{v_J}{b_J} \right).
  \end{align*}
  This proves~\eqref{eq:cone-lattice-points}.
\end{proof}

Thus, we now have three formulas for counting lattice points in $Q_\tau(\mathbf{u}, \mathbf{v})$. The first is from Lemma \ref{lem:postnikov}, the second is from Lemma \ref{lem:aug-formula}, and the third is from Theorem \ref{thm:cone-reciprocity}. An immediate consequence of Theorem~\ref{thm:cone-reciprocity} is the following formula for the Ehrhart polynomial of preorder polytopes.

\begin{corollary}\label{cor:Ehrhart-polynomials-preorder-polytopes}
For every preorder $\tau$ on $[n]$, the Ehrhart polynotial of the preorder polytope $Q_\tau$ is
\begin{equation}\label{eq:ehr-max-binom}
    \Ehr(Q_\tau, t) = \sum_{\mathbf{a} \in \overline{D(G_\tau)}} \prod_{j=1}^n \binom{t + 1}{a_j}.
  \end{equation}
\end{corollary}

\begin{proof}
    Setting $\mathbf{v} = \mathbf{0}$ and $u_1 = \cdots = u_n = t$ in~\eqref{eq:cone-lattice-points} forces $\mathbf{b} = \mathbf{0}$ and kills all terms with $|\mathbf{a}| < n$ (as $\binom{0}{n - |\mathbf{a}|} = \delta_{|\mathbf{a}|, n}$). Formula \eqref{eq:ehr-max-binom} follows by observing that $(\mathbf{a},\mathbf{b}) = (\mathbf{a},\mathbf{0}) \in \overline{D(\widehat{G}_\tau)}$ if and only if $\mathbf{a} \in \overline{D(G_\tau)}$.
\end{proof}

  Recall that, by Ehrhart--Macdonald reciprocity, the valuation $|\mathcal{E}_\tau(-\mathbf{u}, -\mathbf{v})|$ equals the number of lattice points in the (relative) interior of the polytope $Q_\tau(\mathbf{u}, \mathbf{v}),$ provided $\mathbf{u}$ and $\mathbf{v}$ are not both the zero vectors. Together with Lemma~\ref{lem:postnikov}, we obtain the following relation for $\mathcal{E}_\tau(-\mathbf{u}, -\mathbf{v}).$

\begin{corollary}[Reciprocity for $Q_\tau(\mathbf{u}, \mathbf{v})$]\label{cor:reciprocity-preorder-filter-polytopes}
  Let $\tau$ be any preorder on $[n]$. For all $\mathbf{u} = (u_1, \dots, u_n) \in \mathbb{Z}_{\ge 0}^n$ and $\mathbf{v} = (v_J)_{J \in \mathcal{F}(\tau)} \in \mathbb{Z}_{\ge 0}^{\mathcal{F}(\tau)}$, the lattice-point enumerator $\mathcal{E}_\tau(\mathbf{u}, \mathbf{v}) := |Q_\tau(\mathbf{u}, \mathbf{v}) \cap \mathbb{Z}^n|$ given in Theorem \ref{thm:cone-reciprocity} satisfies the relation
  \begin{equation}\label{eq:cone-reciprocity}
    \mathcal{E}_\tau(-\mathbf{u}, -\mathbf{v}) = (-1)^n \mathcal{E}_\tau(\mathbf{u} - \mathbf{1}, \mathbf{v} - \mathbf{e}_{[n]}),
  \end{equation}
  where $\mathbf{e}_{[n]} \in \mathbb{Z}^{\mathcal{F}(\tau)}$ has coordinate $1$ at $J = [n]$ and $0$ at all proper filters $J \subsetneq [n]$.
\end{corollary}
\begin{proof}
    Let $\mathcal{F}^\circ(\tau) := \mathcal{F}(\tau) \setminus \{[n]\}$. In Postnikov's formula (Lemma~\ref{lem:postnikov}) over $D(\widehat{G}_\tau)$, for any $(\mathbf{a}, (b_J)_{J \in \mathcal{F}^\circ(\tau)}) \in D(\widehat{G}_\tau \setminus \{[n]\})$, the $[n]$-coordinate at the full filter $[n]$ ranges freely from $0$ to $b_{[n]} := n - |\mathbf{a}| - \sum_{J \in \mathcal{F}^\circ(\tau)} b_J$. Summing $\sum_{k_{[n]}=0}^{b_{[n]}} \binom{v_{[n]} + k_{[n]} - 1}{k_{[n]}} = \binom{v_{[n]} + b_{[n]}}{b_{[n]}}$ rewrites Postnikov's formula over $\overline{D(\widehat{G}_\tau)}$ as
  \[
    \mathcal{E}_\tau(\mathbf{u}, \mathbf{v}) = \sum_{(\mathbf{a}, \mathbf{b}) \in \overline{D(\widehat{G}_\tau)}} \binom{v_{[n]} + b_{[n]}}{b_{[n]}} \left( \prod_{j=1}^n \binom{u_j + a_j - 1}{a_j}  \prod_{J \in \mathcal{F}^\circ(\tau)} \binom{v_J + b_J - 1}{b_J} \right).
  \]
  Substituting $(-\mathbf{u}, -\mathbf{v})$, applying the identity $\binom{-q + k - 1}{k} = (-1)^k \binom{q}{k}$ to each factor, and using $b_{[n]} + |\mathbf{a}| + \sum_{J \in \mathcal{F}^\circ(\tau)} b_J = n$ gives
  \[
    (-1)^n \mathcal{E}_\tau(-\mathbf{u}, -\mathbf{v}) = \sum_{(\mathbf{a}, \mathbf{b}) \in \overline{D(\widehat{G}_\tau)}} \binom{v_{[n]} - 1}{b_{[n]}} \left( \prod_{j=1}^n \binom{u_j}{a_j} \prod_{J \in \mathcal{F}^\circ(\tau)} \binom{v_J}{b_J} \right) = \mathcal{E}_\tau(\mathbf{u} - \mathbf{1}, \mathbf{v} - \mathbf{e}_{[n]}),
  \] establishing~\eqref{eq:cone-reciprocity}.
\end{proof}

Corollary \ref{cor:reciprocity-preorder-filter-polytopes} resolves Conjecture \ref{conj:double-Ehrhart-recipocity} by
setting $u_1 = \cdots = u_n = u$, $v_{[n]} = v$, and $v_J = 0$ for all $J \neq [n]$ in~\eqref{eq:cone-reciprocity} to obtain $\mathcal{E}_\tau(-u, -v) = (-1)^n \mathcal{E}_\tau(u - 1, v - 1)$.

Lastly, we use Theorem \ref{thm:cone-reciprocity} together with a result by Macmahon \cite[p. 211]{MacMahon2004} to give a proof of Theorem \ref{thm:descent}, thereby resolve Conjecture~\ref{conj:descent-formula} of Athanasiadis and Chapoton.

\begin{proof}[Proof of Theorem~\ref{thm:descent}]
  For any composition/weak composition $\mathbf{a} = (a_1, \dots, a_n) \in \mathbb{Z}_{\ge 0}^n$ summing to $n$, let $\mathfrak{S}_{\mathbf{a}}$ denote the set of all $\sigma = (\sigma_1,\dots, \sigma_n) \in [n]^n$ such that $i$ appears in the coordinates of $\sigma$ exactly $a_i$ times. Then, a classical result of MacMahon \cite[p. 211]{MacMahon2004} gives 
  \[
    \sum_{t \ge 0} \left( \prod_{j=1}^n \binom{t + 1}{a_j} \right) x^t = \frac{\sum_{\sigma \in \mathfrak{S}_{\mathbf{a}}} x^{n - 1 - \des(\sigma)}}{(1 - x)^{n + 1}}.
  \]
  Since $\mathcal{W}_\tau = \bigsqcup_{\mathbf{a} \in \overline{D(G_\tau)}} \mathfrak{S}_{\mathbf{a}}$, summing this identity over all $\mathbf{a} \in \overline{D(G_\tau)}$ and invoking~\eqref{eq:ehr-max-binom} yields
  \[
    \sum_{t \ge 0} \Ehr(Q_\tau, t)\, x^t = \frac{\sum_{\sigma \in \mathcal{W}_\tau} x^{n - 1 - \des(\sigma)}}{(1 - x)^{n + 1}},
  \]
  proving $h^*(Q_\tau, t) = \sum_{\sigma \in \mathcal{W}_\tau} t^{n - 1 - \des(\sigma)}$.
\end{proof}

\section{Magic positivity of preorder polytope}\label{sec:magic-preorder}

In Section~\ref{sec:magic-cone}, we will prove Theorem~\ref{thm:main-cone} for all preorder-filter polytopes $Q_\tau(\mathbf{1}, \mathbf{v})$. However, because that derivation is quite technical and relies on delicate manipulation and recognition of generating functions, we devote the present section to proving magic positivity first for the preorder polytope $Q_\tau = Q_\tau(\mathbf{1}, \mathbf{0})$ (Corollary \ref{cor:magic-positivity-reorder-polytopes}). Seeing how the sign cancellations organize in this foundational special case makes the general proof in Section~\ref{sec:magic-cone} completely natural.

\subsection*{Step 1: Simplifying the magic generating polynomial}

Fix a preorder $\tau$ on $[n]$. By Corollary \ref{cor:Ehrhart-polynomials-preorder-polytopes}, the Ehrhart polynomial of the preorder polytope $Q_\tau$ is
\begin{equation}
    \Ehr(Q_\tau, t) = \sum_{\mathbf{a} \in \overline{D(G_\tau)}} \prod_{j=1}^n \binom{t+1}{a_j}.
\end{equation}
Thus, its magic generating polynomial is given by
\begin{equation}
    \Mag(Q_\tau,w)= (1 - w)^n \Ehr\!\left(Q_\tau, \frac{w}{1 - w}\right) = (1-w)^n\sum_{\mathbf{a} \in \overline{D(G_\tau)}} \prod_{j=1}^n \binom{\frac{1}{1-w}}{a_j}.
\end{equation}
One notices that because every $\mathbf{a} \in \overline{D(G_\tau)}$ satisfies $\sum_{j=1}^n a_j = n$, passing to the magic generating polynomial $\Mag(Q_\tau,w)$ allows us to distribute one power $(1 - w)^{a_j}$ to each $\binom{\frac{1}{1-w}}{a_j}$, turning each lattice point's contribution into a factorized product of univariate polynomials 
\[\phi_{a_j}(w) := (1 - w)^{a_j} \binom{\frac{1}{1 - w}}{a_j}.\]
Note that the ability to distribute one power $(1 - w)^{a_j}$ to each $\binom{\frac{1}{1-w}}{a_j}$ is crucial. It is the reason why magic positivity fails to hold for general $Q_\tau(\mathbf{u},\mathbf{v})$. Consequently, we obtain the following lemma.

\begin{lemma}\label{lem:magic-factorization}
The magic generating polynomial $\Mag(Q_\tau,w)$ expands as
  \begin{equation}\label{eq:C-tau-phi}
    \Mag(Q_\tau,w) = \sum_{\mathbf{a} \in \overline{D(G_\tau)}} \prod_{j=1}^n \phi_{a_j}(w),
  \end{equation}
  where for each integer $a \ge 0$, $\phi_a(w)$ is the polynomial of degree $\max(a - 1, 0)$ given by
  \begin{equation}\label{eq:phi-def}
    \phi_a(w) := (1 - w)^a \binom{\frac{1}{1 - w}}{a} =
    \begin{cases}
      1 & \text{if } a \in \{0, 1\}, \\[6pt]
      \displaystyle\frac{1}{a!} \prod_{r=1}^{a-1} \big(r w - (r - 1)\big) & \text{if } a \ge 2.
    \end{cases}
  \end{equation}
\end{lemma}
\begin{proof}
    The identity \eqref{eq:C-tau-phi} follows from the preceding discussion.
\end{proof}

\subsection*{Step 2: Decomposition by heavy support}

Lemma~\ref{lem:magic-factorization} reveals one difficulty: for $a \ge 3$, $\phi_a(w)$ has \emph{alternating signs} in $w$, so individual lattice points $\mathbf{a} \in \overline{D(G_\tau)}$ do not contribute positively to $\Mag(Q_\tau, w)$. However, because $\phi_0(w) = \phi_1(w) = 1$, the product $\prod_{j=1}^n \phi_{a_j}(w)$ depends \emph{only} on the ``heavy'' coordinates $a_j \geq 2.$ This motivates us to define for each $\mathbf{a} \in \overline{D(G_\tau)}$:
\begin{itemize}
  \item its \emph{heavy support} $H(\mathbf{a}) := \{x \in [n] : a_x \ge 2\}$,
  \item its \emph{excess vector} $\mathbf{d}(\mathbf{a}) = (d_x)_{x \in H(\mathbf{a})} \in \mathbb{Z}_{\ge 1}^{H(\mathbf{a})}$ given by $d_x := a_x - 1 \ge 1$ for $x \in H(\mathbf{a})$, and
  \item its \emph{residue vector} $\boldsymbol{\delta}(\mathbf{a}) = (\delta_y)_{y \in [n] \setminus H(\mathbf{a})} \in \{0, 1\}^{[n] \setminus H(\mathbf{a})}$ given by $\delta_y := a_y \in \{0, 1\}$ for $y \in [n] \setminus H(\mathbf{a})$.
\end{itemize}
\begin{remark}\label{rem:size-of-H}
    There is a unique $\mathbf{a} \in \overline{D(G_\tau)}$ whose heavy support is $\emptyset$, namely $\mathbf{a} = (1,\dots, 1)$. We also note that since $a_1+ \cdots + a_n = n,$ it follows that $|H(\mathbf{a})| \le \lfloor n/2 \rfloor$ (and so $|\boldsymbol{\delta}(\mathbf{a})| \ge \lfloor n/2 \rfloor$). 
\end{remark}

Using this notations, we deduce that
\begin{align*}
    \Mag(Q_\tau,w) =\sum_{H\subseteq [n]}\left(\sum_{\mathbf{d}\in \mathbb{Z}^H_{\geq 1}}\sum_{\substack{\mathbf{a} \in \overline{D(G_\tau)}\\ \mathbf{d}(\mathbf{a}) = \mathbf{d}}} \prod_{x\in H} \phi_{a_x}(w)\right)=\sum_{H\subseteq[n]}\left(\sum_{\mathbf{d}\in\mathbb{Z}^H_{\geq 1}}\sum_{\substack{\mathbf{a} \in \overline{D(G_\tau)}\\ \mathbf{d}(\mathbf{a}) = \mathbf{d}}} \prod_{x\in H} \phi_{d_x+1}(w)\right),
\end{align*}
where we set the term in the parentheses equal to 1 when $H = \emptyset.$ For every nonempty $H \subseteq [n]$ and every $\mathbf{d}\in \mathbb{Z}^H_{\geq 1}$, we define
\begin{equation}\label{eq:N_H-def}
  N_H(\mathbf{d}) := \#\left\{\mathbf{a} \in \overline{D(G_\tau)} : \mathbf{d}(\mathbf{a}) = \mathbf{d}\right\}.
\end{equation}
That is, for a given $\mathbf{d}\in \mathbb{Z}^H_{\geq 1}$, $N_H(\mathbf{d})$ is the number of all draconian sequences in $\overline{D(G_\tau)}$ whose excess vectors are equal to $\mathbf{d}.$ With this notation, we obtain
\begin{align}\label{eq:heavy-decomposition}
    \Mag(Q_\tau,w) =1+\sum_{\substack{\emptyset \neq H\subseteq[n]}}\left(\sum_{\mathbf{d}\in\mathbb{Z}^H_{\geq 1}}N_H(\mathbf{d})\prod_{x\in H} \phi_{d_x+1}(w)\right).
\end{align}
By Remark \ref{rem:size-of-H}, the expression \eqref{eq:heavy-decomposition} is in fact a finite sum over $H \subseteq [n]$ such that $|H| \le \lfloor n/2 \rfloor$, and over a finite number of vectors $\mathbf{d} \in \mathbb{Z}^H_{\ge 1}$. Thus, we obtain the following more compact expression.

\begin{lemma}\label{lem:heavy-support-bijection}
  For every nonempty subset $H \subseteq [n]$, let \begin{equation}\label{eq:C_H}
      C_{H}(w) := \sum_{\mathbf{d} \in \mathbb{Z}_{\ge 1}^H} N_{H}(\mathbf{d}) \prod_{x \in H} \phi_{d_x + 1}(w).
  \end{equation}
    Then
\begin{equation}\label{eq:C-tau-H-decomp}
    \Mag(Q_\tau, w) = 1 + \sum_{\emptyset\neq H \subseteq [n]} C_{H}(w).
  \end{equation}
\end{lemma}
\begin{proof}
    The identity \eqref{eq:C-tau-H-decomp} follows directly from \eqref{eq:heavy-decomposition}.
\end{proof}

Lastly, we give a key description of the number $N_H(\mathbf{d})$ defined in \eqref{eq:N_H-def}. To state it, we first define for each nonempty subset $H \subseteq [n]$ the bipartite graph
 \[B_H:=G_\tau[H,H^c] \text{ where } H^c := [n] \setminus H.\]

\begin{lemma}\label{lem:N_H-interpretation}
    Let $H \subseteq [n]$ be nonempty. Then the map $\mathbf{a} \mapsto (\boldsymbol{\delta}(\mathbf{a}), \mathbf{d}(\mathbf{a}))$ defines a bijection from $\big\{\mathbf{a} \in \overline{D(G_\tau)} : H(\mathbf{a}) = H\big\}$ to  $\overline{D(B_H^+)} \cap \big(\{0, 1\}^{H^c} \times \mathbb{Z}_{\ge 1}^H\big).$ Consequently, for every $\mathbf{d}\in \mathbb{Z}^H_{\geq 1}$
\begin{equation}\label{eq:N_H-interpretation}
  N_H(\mathbf{d}) = \#\left\{ \boldsymbol{\delta} \in \{0, 1\}^{H^c} : (\boldsymbol{\delta}, \mathbf{d}) \in \overline{D(B_H^+)} \right\}.
\end{equation}
\end{lemma}

\begin{proof}
  Clearly $\mathbf{a} \mapsto (\boldsymbol{\delta}, \mathbf{d})$ is a bijection from $\{\mathbf{a} \in \mathbb{Z}_{\ge 0}^n : H(\mathbf{a}) = H\}$ onto $\{0, 1\}^{H^c} \times \mathbb{Z}_{\ge 1}^H$, with $|\mathbf{a}| = n$ if and only if $|\boldsymbol{\delta}| + |\mathbf{d}| = n - |H| = |H^c|$. Write the vertices of $B_H^{+}$ as $(\{\ell'_y : y \in H^c\} \sqcup \{\ell_x : x \in H\}) \sqcup \{r_y : y \in H^c\}$.

  \medskip
  \noindent\emph{($\Longrightarrow$):} Let $\mathbf{a} \in \overline{D(G_\tau)}$ with $H(\mathbf{a}) = H$, and choose a $G_\tau$-draconian graph $T$ as in Lemma~\ref{lem:cone-aug-draconian} (with $\mathbf{b} = \mathbf{0}$), so $\deg_T(r_z) = 1$ for all $z \in [n]$ and $(\ell_z, r_z) \in E(T)$ whenever $a_z \ge 1$. For each $x \in H$, since $a_x \ge 2$, $(\ell_x, r_x)$ is the unique edge of $T$ incident to $r_x$ For each $y \in H^c$, since $a_y = \delta_y \in \{0, 1\}$, $\ell_y$ is either isolated ($\delta_y = 0$) or incident solely to $(\ell_y, r_y)$ ($\delta_y = 1$). Deleting $\{r_x : x \in H\}$ (which removes only $\{(\ell_x, r_x) : x \in H\}$), replacing $(\ell_y, r_y)$ with $(\ell'_y, r_y)$ whenever $\delta_y = 1$, and deleting $\{\ell_y : y \in H^c\}$ yields a $B_H^{+}$-draconian graph $T_H$ with left-degree sequence $(\boldsymbol{\delta}, \mathbf{d})$, so $(\boldsymbol{\delta}, \mathbf{d}) \in \overline{D(B_H^{+})}$ by Lemma~\ref{lem:G-draconian-graph-sequence}.

  \medskip
  \noindent\emph{($\Longleftarrow$):} Conversely, let $T_H$ be a $B_H^{+}$-draconian graph representing $(\boldsymbol{\delta}, \mathbf{d}) \in \overline{D(B_H^{+})} \cap \big(\{0, 1\}^{H^c} \times \mathbb{Z}_{\ge 1}^H\big)$ (Lemma~\ref{lem:G-draconian-graph-sequence}), so $|\boldsymbol{\delta}| + |\mathbf{d}| = |H^c|$ and $\deg_{T_H}(r_y) = 1$ for all $y \in H^c$. Since $\ell'_y$ is adjacent only to $r_y$ in $B_H^{+}$, reversing the \emph{surgery} above---restoring $\{r_x : x \in H\}$ with edges $\{(\ell_x, r_x) : x \in H\}$, replacing each $(\ell'_y, r_y) \in E(T_H)$ by $(\ell_y, r_y)$, and deleting $\{\ell'_y : y \in H^c\}$---produces a $G_\tau$-draconian graph $T$ with left-degree sequence $\mathbf{a}$ and $|\mathbf{a}| = n$, whence $\mathbf{a} \in \overline{D(G_\tau)}$.
\end{proof}

\subsection*{Step 3: Counting draconian sequences with a given excess vector}

Recall that $N_H(\mathbf{d})$ is the number of all draconian sequences in $\overline{D(G_\tau)}$ whose excess vectors are equal to $\mathbf{d}.$ Using the identity \eqref{eq:N_H-interpretation}, we observe that $N_H(\mathbf{d})$ is the coefficient of $\prod_{x \in H} \binom{y_x}{d_x}$ in the formula for $|P_{B_H}(\mathbf{y}) \cap \mathbb{Z}^R|$ given in Lemma~\ref{lem:aug-formula}, where $B_H := G[H,H^c]$. By Postnikov's formula \eqref{eq:prelim-postnikov} given in Lemma~\ref{lem:postnikov}, the exact same polynomial expands as $\prod_{x \in H} \binom{y_x + k_x - 1}{k_x}$ over $\mathbf{k} \in D(B_H)$. We now use these two expressions of $|P_{B_H}(\mathbf{y}) \cap \mathbb{Z}^R|$ to provide a formula for $N_H(\mathbf{d}).$ 

\begin{lemma}\label{lem:counting-N_H}
        Let $H \subseteq [n]$ nonempty. Then, for every $\mathbf{d} \in \mathbb{Z}_{\ge 1}^H$,
  \begin{equation}\label{eq:N-B-pascal}
    N_H(\mathbf{d}) = \sum_{\mathbf{k} \in D(B_H)_{\ge 1}} \prod_{x \in H} \binom{k_x - 1}{d_x - 1}.
  \end{equation}
\end{lemma}
\begin{proof}
For $\mathbf{d} \in \mathbb{Z}^H_{\ge 0},$ define $\tilde{N}_H(\mathbf{d}) := \#\left\{ \boldsymbol{\delta} \in \{0, 1\}^{H^c} : (\boldsymbol{\delta}, \mathbf{d}) \in \overline{D(B_H^+)} \right\}.$ Then, by Lemma \ref{lem:N_H-interpretation}, for every $\mathbf{d} \in \mathbb{Z}^H_{\ge 1}$ we have that $N_H(\mathbf{d}) = \tilde{N}_H(\mathbf{d})$. Equating Lemma~\ref{lem:aug-formula} and Lemma~\ref{lem:postnikov} for $|P_{B_H}(\mathbf{y}) \cap \mathbb{Z}^R|$ as polynomials in $\mathbf{y} = (y_x)_{x \in H}$ gives
  \begin{equation}\label{eq:two-expansions-PB}
    \sum_{\mathbf{d} \in \mathbb{Z}_{\ge 0}^H} \tilde{N}_H(\mathbf{d}) \prod_{x \in H} \binom{y_x}{d_x} = \sum_{\mathbf{k} \in D(B_H)} \prod_{x \in H} \binom{y_x + k_x - 1}{k_x}.
  \end{equation}
  By the Chu--Vandermonde identity \cite[Example~1.1.17]{EC1},
  \begin{equation}\label{eq:chu-vandermonde-piece}
    \binom{y_x + k_x - 1}{k_x} =
    \begin{cases}
      \binom{y_x}{0} & \text{if } k_x = 0, \\[6pt]
      \displaystyle\sum_{d_x = 1}^{k_x} \binom{k_x - 1}{d_x - 1} \binom{y_x}{d_x} & \text{if } k_x \ge 1.
    \end{cases}
  \end{equation}
  Since $\left\{\prod_{x \in H} \binom{y_x}{d_x}\right\}_{\mathbf{d} \in \mathbb{Z}_{\ge 0}^H}$ is a $\mathbb{Q}$-basis of $\mathbb{Q}[y_x : x \in H]$ (see, e.g.,~\cite[Proposition~XI.1.12]{CC97}), extracting the coefficient of $\prod_{x \in H} \binom{y_x}{d_x}$ for $\mathbf{d} \in \mathbb{Z}_{\ge 1}^H$ yields~\eqref{eq:N-B-pascal}.
\end{proof}

As a consequence, we obtain the following expression for the polynomial $C_H(u)$ defined in \eqref{eq:C_H}.

\begin{lemma}\label{lem:C_H-identity}
  Let $H \subseteq [n]$ be nonempty. Then the polynomial $C_H(w)$ defined in \eqref{eq:C_H} is given by
  \begin{equation}\label{eq:C-H-T_k}
    C_H(w)= \sum_{\mathbf{k} \in D(B_H)_{\ge 1}} \prod_{x \in H} T_{k_x}(w),
  \end{equation}
  where 
\begin{equation}\label{eq:T_k}
      T_k(w) := \sum_{d=1}^k \binom{k - 1}{d - 1} \phi_{d + 1}(w) \text{ for } k \ge 1.
  \end{equation}
\end{lemma}

\begin{proof}
  Substituting the identify~\eqref{eq:N-B-pascal} for $N_H(\mathbf{d})$ into \[C_H(w) := \sum_{\mathbf{d} \in \mathbb{Z}_{\ge 1}^H} N_H(\mathbf{d}) \prod_{x \in H} \phi_{d_x + 1}(w)\] 
  and interchanging the sums over $\mathbf{d}$ and $\mathbf{k}$ gives~\eqref{eq:C-H-T_k}.
\end{proof}

\subsection*{\texorpdfstring{Step 4: Binomial recurrence reduction for $T_k(w)$}{Step 4 Binomial recurrence reduction}}

By Lemma \ref{lem:C_H-identity}, we deduce that
\begin{equation}\label{eq:magic-decomposition}
  \Mag(Q_\tau, w) = 1 + \sum_{\emptyset \neq H \subseteq [n]} \sum_{\mathbf{k} \in D(B_H)_{\geq 1}} \prod_{x \in H} T_{k_x}(w).
\end{equation}
Thus, to establish the magic positivity for the preorder polytope $Q_\tau$, it suffices to show that the polynomial $T_k(w)$ has only nonnegative coefficients for all $k \ge 1.$ To see this, we introduce, for each integer $m \ge 0$, another polynomial
\begin{equation}\label{eq:R_m}
      R_m(w) := \sum_{s=0}^m \binom{m}{s} (s + 1)\phi_{s + 1}(w).
  \end{equation}
One might notice the resemblance of $R_m(w)$ and $T_k(w)$ defined in \eqref{eq:T_k}. In fact, the two polynomials are related as shown in the following lemma.

\begin{lemma}\label{lem:T_k-recurrence}
  For every integer $k \ge 1$, we have that
  \begin{equation}\label{eq:Q-k-R-rel}
    (k + 1) T_k(w) = w R_{k - 1}(w).
  \end{equation}
\end{lemma}

\begin{proof}
  From~\eqref{eq:phi-def}, $(s + 2)\phi_{s + 2}(w) = \big((s + 1)w - s\big)\phi_{s + 1}(w)$ for all $s \ge 0$, or equivalently
  \[
    (s + 1)w\,\phi_{s + 1}(w) = (s + 2)\phi_{s + 2}(w) + s\phi_{s + 1}(w).
  \]
  Multiplying by $\binom{k - 1}{s}$ and summing over $s = 0, \dots, k - 1$ gives
 \begin{align*}
    w R_{k - 1}(w)
    &= \sum_{s=0}^{k-1} \binom{k - 1}{s} (s + 2)\phi_{s + 2}(w) + \sum_{s=1}^{k-1} \binom{k - 1}{s}s\phi_{s + 1}(w).
  \end{align*}
 Re-indexing $d := s + 1$ in the first sum on the right, and using $s\binom{k - 1}{s} = \binom{k - 1}{s - 1}(k - s)$ in the second sum gives
  \begin{align*}
    w R_{k - 1}(w)
    &= \sum_{d=1}^k \binom{k - 1}{d - 1} (d + 1)\phi_{d + 1}(w) + \sum_{d=1}^k \binom{k - 1}{d - 1} (k - d)\phi_{d + 1}(w) \\
    &= (k + 1) \sum_{d=1}^k \binom{k - 1}{d - 1} \phi_{d + 1}(w) = (k + 1) T_k(w). \qedhere
  \end{align*}
\end{proof}

\subsection*{\texorpdfstring{Step 5: Generating function and strict positivity of $T_k(w)$}{Step 5 Generating function and strict positivity of }}

We now show that the polynomial $T_k(w)$ has only nonnegative coefficients for all integers $k \ge 1,$ and deduce the magic positivity for every preorder polytope.

\begin{lemma}\label{lem:T_k-pos}
  The generating function of $R_m(w)$ is given by
  \begin{equation}\label{eq:T_k-gf}
    \sum_{m=0}^\infty R_m(w)\, z^m = \exp\!\left( \sum_{r=1}^\infty \big(1 + w + w^2 + \cdots + w^r\big) \frac{z^r}{r} \right).
  \end{equation}
  Consequently, for every $k \ge 1$, $T_k(w) = \frac{w}{k + 1} R_{k - 1}(w)$ is a polynomial in $w$ with strictly positive rational coefficients in $w^1, w^2, \dots, w^k$.
\end{lemma}

\begin{proof}
  Write 
  \[\alpha_s(w) := (s + 1)\phi_{s + 1}(w) = (s + 1)(1 - w)^{s + 1}\binom{\frac{1}{1 - w}}{s + 1} = (1 - w)^s \binom{\frac{w}{1 - w}}{s}.
\] 
Then, we have $R_m(w) = \sum_{s=0}^m \binom{m}{s}\alpha_s(w)$ and
\[A(y) := \sum_{s=0}^\infty \alpha_s(w)\, y^s = \big(1 + (1 - w)y\big)^{\frac{w}{1 - w}}.\]
Using $\sum_{m=s}^\infty \binom{m}{s} z^m = \frac{z^s}{(1 - z)^{s + 1}}$ gives \emph{Euler's series transformation} (also appears in ~\cite{Pro94,Boy18})
  \[
    \sum_{m=0}^\infty R_m(w)\, z^m
    = \sum_{s=0}^\infty \alpha_s(w) \sum_{m=s}^\infty \binom{m}{s} z^m
    = \frac{1}{1 - z} \sum_{s=0}^\infty \alpha_s(w) \left(\frac{z}{1 - z}\right)^s
    = \frac{1}{1 - z}\, A\!\left(\frac{z}{1 - z}\right).
  \]
  Substituting $A\!\left(\frac{z}{1 - z}\right) = \left(1 + \frac{(1 - w)z}{1 - z}\right)^{\frac{u}{1 - w}} = \left(\frac{1 - wz}{1 - z}\right)^{\frac{u}{1 - w}}$, we obtain
  \begin{align*}
    \sum_{m=0}^\infty R_m(w)\, z^m
    &= \frac{1}{1 - z} \left( \frac{1 - wz}{1 - z} \right)^{\frac{w}{1 - w}}
     = \frac{1}{1 - wz} \left( \frac{1 - wz}{1 - z} \right)^{\frac{1}{1 - w}} \\
    &= \exp\!\left( -\ln(1 - wz) + \frac{1}{1 - w}\big(\ln(1 - wz) - \ln(1 - z)\big) \right).
  \end{align*}
  Expanding $-\ln(1 - wz) = \sum_{r=1}^\infty u^r \frac{z^r}{r}$ and $-\ln(1 - z) = \sum_{r=1}^\infty \frac{z^r}{r}$, we rewrite the exponent
  \begin{align*}
      -\ln(1 - wz) + \frac{1}{1 - w}\big(\ln(1 - wz) - \ln(1 - z)\big) &=
    \sum_{r=1}^\infty \left( w^r + \frac{1 - w^r}{1 - w} \right) \frac{z^r}{r}\\
    &= \sum_{r=1}^\infty \big(1 + w + w^2 + \cdots + w^r\big) \frac{z^r}{r},
  \end{align*}
  proving~\eqref{eq:T_k-gf}. Because every coefficient inside $\exp(\cdot)$ has strictly positive rational coefficients in $w$, $R_m(w)$ has strictly positive rational coefficients in $w^0, \dots, w^m$. Consequently, by Lemma~\ref{lem:T_k-recurrence}, $T_k(w)$ has strictly positive rational coefficients in $w^1, \dots, w^k$.
\end{proof}

In Table \ref{tab:T_k-small}, we compare $\phi_{k+1}$ and the strictly positive transformed polynomials $R_{k-1}$ and $T_k$ for $k \in [4].$ One notices that $R_{k-1}$ is palindromic and unimodal. These properties of $R_{k-1}$ are not coincident as shown later in Proposition \ref{prop:R_k-palindromic}. 

\begin{table}[htbp]
  \centering
  \renewcommand{\arraystretch}{1.45}
  \begin{tabular}{|c|l|l|l|}
    \hline
    $k$ & $\phi_{k+1}(w)$ & $R_{k-1}(w)$ & $T_k(w) = \frac{w}{k+1} R_{k-1}(w)$ \\
    \hline
    $1$ & $\frac{1}{2}w$ & $1$ & $\frac{1}{2}w$ \\
    \hline
    $2$ & $\frac{1}{6}(2w^2 - w)$ & $1 + w$ & $\frac{1}{3}(w + w^2)$ \\
    \hline
    $3$ & $\frac{1}{24}(6w^3 - 7w^2 + 2w)$ & $\frac{1}{2}(2 + 3w + 2w^2)$ & $\frac{1}{8}(2w + 3w^2 + 2w^3)$ \\
    \hline
    $4$ & $\frac{1}{120}(24w^4 - 46w^3 + 29w^2 - 6w)$ & $\frac{1}{6}(6 + 11u + 11w^2 + 6w^3)$ & $\frac{1}{30}(6w + 11w^2 + 11w^3 + 6w^4)$ \\
    \hline
  \end{tabular}
  \caption{Comparison of $\phi_{k+1}(w)$, $R_{k-1}(w)$, and $Q_k(w)$ for $1 \le k \le 4$.}
  \label{tab:T_k-small}
\end{table}

\begin{proof}[Proof of Corollary \ref{cor:magic-positivity-reorder-polytopes}]
    Since
\begin{equation}\label{eq:preorder-master}
 \Mag(Q_\tau, w) = 1 + \sum_{\emptyset \neq H \subseteq [n]} \sum_{\mathbf{k} \in D(B_H)_{\geq 1}} \prod_{x \in H} T_{k_x}(w),
\end{equation}
it follows from Lemma \ref{lem:T_k-pos} that $Q_\tau$ is magic positive. By Lemma \ref{lem:branden}, magic positivity of $Q_\tau$ implies that its $h^*$-polynomial has only real (nonpositive) roots and has (ultra) log-concave and unimodal coefficients.
\end{proof}

\begin{remark}
Since $h^*(Q_\tau,t)$ is real-rooted, the descent polynomial $g_\tau(t) := \sum_{\sigma \in \mathcal{W}_\tau}t^{ \des(\sigma)} = t^{n-1}h^*(Q_\tau,t^{-1})$ is also real-rooted.
\end{remark}

\begin{example}\label{ex:fig1}
  Let $\tau$ be the preorder on $[5]$ shown in Figure~\ref{fig:tau-G-tau}. Using $Q_1(w) = \frac{1}{2}w$ and $Q_2(w) = \frac{1}{3}(w + w^2)$ from Table~\ref{tab:T_k-small}, the nonempty subsets $H \subseteq [5]$ with $D(B_H)_{\ge 1} \neq \emptyset$ in~\eqref{eq:preorder-master} are:
  \begin{enumerate}
    \item $H = \{1\}, \{2\}, \{3\}$: each has $|I_x| = 2$, so $D(B_H)_{\ge 1} = \{(1), (2)\}$, contributing $3\big(Q_1(w) + Q_2(w)\big) = \frac{5}{2}w + w^2$.
    \item $H = \{1, 2\}$ or $\{3, 2\}$: each has $D(B_H)_{\geq 1} = \{(1, 1), (1, 2), (2, 1)\}$, contributing $2\big(Q_1(w)^2 + 2Q_1(w)Q_2(w)\big) = \frac{7}{6}w^2 + \frac{2}{3}w^3$.
  \end{enumerate}
  Summing and adding 1 give $\Mag(Q_\tau, w) = 1 + \frac{5}{2}w + \frac{13}{6}w^2 + \frac{2}{3}w^3$.
\end{example}


We denote by $\mathfrak{S}_m$ the set of all permutations of the set $[m]$, and write every element $\pi \in \mathfrak{S}_m$ using cycle notation. The next proposition establishes the palindromicity of the polynomials $R_k(u)$ demonstrated in Table \ref{tab:T_k-small} in terms of cycles of permutations.

\begin{proposition}\label{prop:R_k-palindromic}
  For every integer $k \ge 0$, the polynomial $R_k(w)$ has degree $k$, leading and constant coefficients equal to $1$, and admits the expansion
  \begin{equation}\label{eq:Rk-cycle}
    k!\, R_k(w) = \sum_{\pi \in \mathfrak{S}_k} \prod_{C \in \operatorname{cyc}(\pi)} \big(1 + w + w^2 + \cdots + w^{|C|}\big),
  \end{equation}
  where $\operatorname{cyc}(\pi)$ denotes the set of disjoint cycles of $\pi$ (with the empty product equal to $1$ for $k = 0$). In particular, $R_k(w)$ is palindromic and unimodal for all integers $k \ge 0.$
\end{proposition}

\begin{proof}
  Rewriting~\eqref{eq:T_k-gf} as an exponential generating function in $z$,
  \[
    \sum_{k=0}^\infty \big(k!\, R_k(w)\big) \frac{z^k}{k!}
    = \exp\!\left( \sum_{r=1}^\infty \big(1 + w + w^2 + \cdots + w^r\big) \frac{z^r}{r} \right),
  \]
  and applying the permutation version of the Exponential Formula~\cite[Corollary~5.1.9]{EC2} with cycle weight $f_r(w) := 1 + w + w^2 + \cdots + w^r$ (for $r \ge 1$) immediately yields~\eqref{eq:Rk-cycle}
  \[
    k!\, R_k(w) = \sum_{\pi \in \mathfrak{S}_k} P_\pi(w),
    \qquad \text{where} \qquad
    P_\pi(w) := \prod_{C \in \operatorname{cyc}(\pi)} f_{|C|}(u).
  \]
  For each cycle $C \in \operatorname{cyc}(\pi)$, the polynomial $f_{|C|}(w) = 1 + w + \cdots + w^{|C|}$ has positive coefficients and is palindromic and unimodal of degree $|C|$, satisfying $w^{|C|} f_{|C|}(1/w) = f_{|C|}(w)$. Since the cycle lengths of any $\pi \in \mathfrak{S}_k$ sum to $\sum_{C \in \operatorname{cyc}(\pi)} |C| = k$, each summand $P_\pi(w)$ has degree $k$, constant and leading coefficients equal to $1$, and satisfies
  \[
    w^k P_\pi(1/w)
    = \prod_{C \in \operatorname{cyc}(\pi)} \Big(w^{|C|} f_{|C|}(1/w)\Big)
    = \prod_{C \in \operatorname{cyc}(\pi)} f_{|C|}(w)
    = P_\pi(w).
  \]
  Moreover, because any product of palindromic unimodal polynomials with nonnegative coefficients is again palindromic and unimodal~\cite[Proposition~1]{Sta89}, every $P_\pi(w)$ is palindromic and unimodal with center of symmetry $k/2$. Summing $P_\pi(w)$ over all $k!$ permutations $\pi \in \mathfrak{S}_k$ preserves both palindromicity about $k/2$ and unimodality, and dividing by $k!$ shows that $R_k(w)$ is palindromic and unimodal with leading and constant coefficients equal to $1$.
\end{proof}

\subsection{\texorpdfstring{Connection with the $\gamma$-polynomial of preorders}{Connection with the gamma-polynomial of preorders}}\label{subsec:gamma-connection}

The expansion~\eqref{eq:magic-decomposition} of $\Mag(Q_\tau, w)$ bears a striking structural relationship to the \emph{$\gamma$-polynomial} $\gamma_\tau(t)$ governing the \emph{support enumerator} of $Q_\tau$ studied in the author joint work~\cite{DHLTW26} and~\cite{Thawinrak2026support}. We refer the reader to \cite{DHLTW26} and \cite{Thawinrak2026support} for more details regarding these polynomials as well as their connections to several other combinatorial objects. 

For any bipartite graph $G$ between left vertex set $\{\ell_i : i \in [m]\}$ and right vertex set $\{r_j : j \in [n]\}$, and any subsets $A \subseteq [m]$ and $B \subseteq [n]$, we write $G[A, B]$ for the induced subgraph of $G$ on $\{\ell_i : i \in A\} \cup \{r_j : j \in B\}$, and set
\begin{equation}\label{eq:M_G}
  \mathcal{M}_G := \left\{ (A, B) : A \subseteq [m],\ B \subseteq [n],\ \text{and } G[A, B] \text{ has a perfect matching} \right\}.
\end{equation}
For a preorder $\tau$ on $[n]$, the \emph{$\gamma$-polynomial} of $\tau$~\cite{Thawinrak2026support} is defined by
\begin{equation}\label{eq:gamma-polynomial}
  \gamma_\tau(t) := \sum_{i=0}^{\lfloor n/2 \rfloor} \gamma_i(\tau)\, t^i, \qquad \gamma_i(\tau) := \big|\Gamma^{(i)}(\tau)\big|,
\end{equation}
where $\Gamma^{(i)}(\tau) := \left\{ (T, S) \in \mathcal{M}_{G_\tau} : T \cap S = \emptyset,\ |T| = |S| = i \right\}$. The name ``$\gamma$-polynomials" comes from the fact that the coefficients $\gamma_i(\tau)$ are from establishing the $\gamma$-positivity of the support enumerators of $Q_\tau$.

Since for each $H \subseteq [n]$ we have $B_H = G_\tau[H,H^c]$, evaluating $N_H$ in ~\eqref{eq:N-B-pascal} at the all-ones excess vector $\mathbf{d} = \mathbf{1}_H := (1, \dots, 1) \in \mathbb{Z}_{\ge 1}^H$ shows that $\Mag(Q_\tau, u)$ and $\gamma_\tau(t)$ are generating functions over the \emph{exact same} index set $\{(H, \mathbf{k}) : H \subseteq [n],\ \mathbf{k} \in D(B_H)_{\ge 1}\}$. The following proposition makes this relation more precise.

\begin{proposition}\label{prop:gamma-magic-connection}
  Let $\tau$ be any preorder on $[n]$. For every nonempty subset $H \subseteq [n]$ of size $|H| =: i$, we have
  \begin{equation}\label{eq:gamma-fibre-NB}
    \#\big\{S \subseteq [n] : (H, S) \in \Gamma^{(i)}(\tau)\big\} = N_{H}(\mathbf{1}_H) = \big|D(B_H)_{\geq 1}\big|.
  \end{equation}
  Consequently, the $\gamma$-polynomial of $\tau$ admits the expansion
  \begin{equation}\label{eq:gamma-Dplus}
    \gamma_\tau(t) = 1 + \sum_{\emptyset \neq H \subseteq [n]} \big|D(B_H)_{\geq 1}\big|\, t^{|H|} = 1 + \sum_{\emptyset\neq H \subseteq [n]} \sum_{\mathbf{k} \in D(B_H)_{\geq 1}} \prod_{x \in H} t.
  \end{equation}
\end{proposition}

\begin{proof}
  Note that $\gamma_0(\tau) = |\Gamma^{(0)}(\tau)| = 1$. Now fix $H \subseteq [n]$ with $|H| = i \ge 1$. Subsets $S \subseteq [n]$ satisfying $H \cap S = \emptyset$ and $|S| = i$ are in bijection with $0$-$1$ vectors $\boldsymbol{\delta} \in \{0, 1\}^{H^c}$ of weight $|\boldsymbol{\delta}| = n - 2i$ via $S = \{y \in H^c : \delta_y = 0\}$. In $B_H^{+}$, each adjoined left vertex $l'_y$ ($y \in H^c$) is adjacent solely to $y$. Thus $(\boldsymbol{\delta}, \mathbf{1}_H) \in \overline{D(B_H^{+})}$ if and only if, after matching each $y \in H^c \setminus S$ ($\delta_y = 1$) to $l'_y$, the remaining right vertices $S$ and left vertices $H$ each have degree~$1$ in $B_H[H, S] = G_\tau[H, S]$, i.e., $G_\tau[H, S]$ has a perfect matching, or $(H, S) \in \Gamma^{(i)}(\tau)$. By~\eqref{eq:N_H-interpretation}, the number of such subsets $S$ is $N_{H}(\mathbf{1}_H)$.

  On the other hand, evaluating Lemma~\ref{lem:counting-N_H}~\eqref{eq:N-B-pascal} at $\mathbf{d} = \mathbf{1}_H$ gives
  \[
    N_{H}(\mathbf{1}_H) = \sum_{\substack{\mathbf{k} \in D(B_H)_{\ge 1}}} \prod_{x \in H} \binom{k_x - 1}{0} = \sum_{\mathbf{k} \in D(B_H)_{\ge 1}} 1 = \big|D(B_H)_{\ge 1}\big|,
  \]
  proving~\eqref{eq:gamma-fibre-NB}. Summing over all nonempty $H \subseteq [n]$ and adding $\gamma_0(\tau) = 1$ yield~\eqref{eq:gamma-Dplus}.
\end{proof}

\subsection{\texorpdfstring{$h^*(Q_\tau, t)$ and other descent polynomials}{h and other descent polynomials}}

We have shown in Theorem \ref{thm:descent} and Corollary \ref{cor:magic-positivity-reorder-polytopes} that the $h^*$-polynomials of preorder polytopes $Q_\tau$ have the form $h^*(Q_\tau, t) = \sum_{\sigma \in \mathcal{W}_\tau} t^{n - 1 - \des(\sigma)}$, and are real-rooted. We now explain how these $h^*$-polynomials unify classical and modern descent polynomials across several prominent families (and establish real-rootedness simultaneously for all of them) as $\tau$ varies over $[n]$.

\begin{enumerate}
  \item \textbf{Classical Eulerian polynomials:} Let $\tau$ be the \emph{antichain} on $[n]$, i.e., $x \le_\tau y \iff x = y$. Then $Q_\tau = [0, 1]^n$, $\mathcal{W}_\tau = \mathfrak{S}_n$, and $h^*(Q_\tau, t) = A_n(t)$ is the Eulerian polyomial.
  \item \textbf{Sum of Simon newcomb/multiset Eulerian polynomials:} Let $\tau$ be the preorder with a \emph{single equivalence class} $[n]$, i.e., $x \le_\tau y$ for all $x, y \in [n]$. Let $g(t)$ be the sum of all size-$n$-multiset Eulerian polynomials (see \cite[Section 12.3]{PostnikovReinerWilliams2008}). Then $Q_\tau = n\Delta_{[n]}^0$, $\mathcal{W}_\tau = [n]^n$, and $h^*(Q_\tau, t) = \sum_{\sigma \in [n]^n} t^{n - 1 - \des(\sigma)} = t^{n-1}g(t^{-1})$. Thus, this gives the real-rootedness of $g(t)$, which is also established in \cite[Theorem 3(a)]{AthanasiadisDouvropoulosKalampogiaEvangelinou2024} for a more general class of polynomials.
  \item \textbf{Classical parking function descent polynomials:} When $\tau$ is the \emph{linear chain} $1 \prec_\tau 2 \prec_\tau \cdots \prec_\tau n$, $Q_\tau$ is the Pitman--Stanley polytope $\Pi_n(\mathbf{1})$ and $\mathcal{W}_\tau = \PF_n$ is the set of classical parking functions of length $n$ ~\cite{Yan2015Parking, KonheimWeiss1966}. Let $D_n(t) := \sum_{\sigma \in \PF_n}t^{\des(\sigma)}$ be the corresponding descent polynomial of parking functions. Then $h^*(\Pi_n, t) = \sum_{\sigma \in \PF_n} t^{n - 1 - \des(\sigma)} = t^{n-1}D_n(t^{-1})$. Thus, this gives the real-rootedness of $D_n(t)$, which is also established in \cite[Corollary 7.1]{Alexandersson2026ParkingSmirnov}.
  \item \textbf{$\mathbf{u}$-parking functions descent polynomials:} When $\tau$ is a \emph{chain of equivalence classes} of sizes $(r_1, \dots, r_p)$, $Q_\tau$ is the composition polytope of~\cite{Athanasiadis2026LatticePoint}, and $\mathcal{W}_\tau$ is the set of $\mathbf{u}$-parking functions \cite{KungYan2003} for $\mathbf{u} = (u_1,\dots,u_n)$ where $u_i = r_1+\cdots + r_k$ for $i$ in the $k^{\mathrm{th}}$-class.
  \item \textbf{Tree-parking descent polynomials:} When $\tau$ is a \emph{rooted tree (or arbor)} whose vertices partition $[n]$, $Q_\tau$ is the arbor polytope of Chapoton~\cite{Chapoton2025Arbors} and Athanasiadis, Xiao, and Yan~\cite{AXY26}, and $\mathcal{W}_\tau$ is the set of tree-parking functions \cite{Panholzer2021ParkingFunctionVarieties} on $\tau$.
\end{enumerate}

It is instructive to contrast preorder polytopes with another classical poset associated polytopes. For a naturally labeled poset $P$ on $[n]$, the $h^*$-polynomial of Stanley's \emph{order polytope} $\mathcal{O}(P) = \{\mathbf{x} \in [0, 1]^n : x_i \le x_j \text{ whenever } i \le_P j\}$~\cite{Sta86} is the $P$-Eulerian polynomial $W(P; t)$ enumerating linear extensions of $P$ by descents. The celebrated Neggers--Stanley conjecture~\cite{Neg78,Sta89} predicted that $W(P; t)$ has only real zeros for every finite poset $P$, an assertion that was ultimately disproved by Br\"and\'en~\cite{Bra04} for arbitrary labelings and by Stembridge~\cite{Ste07} for naturally labeled posets. By contrast, our resolution of Conjecture~4.8 of~\cite{AC26} shows that replacing $\mathcal{O}(P)$ by the preorder polytope $Q_P$ yields a parallel story but with $h^*$-polynomial that is real-rooted for \emph{every} finite poset (in fact for every finite preposet).

Note that the $h^*$-polynomials of preorder polytopes also has another interpretation. By Ehrhart--Zeta duality $\Ehr(Q_\tau, t) = \mathcal{Z}(P_{\tau^*}, t + 1)$ (see \cite[Theorem~1.5(b)]{AC26} for more details), $h^*(Q_\tau, t)$ also equals the $h$-polynomial $h(\Delta(D(G_\tau)), t)$ of the order complex of $D(G_\tau)$ where we view $D(G_\tau)$ as the poset equipped with the componentwise order, i.e., $(a_1,\dots, a_m) \le (b_1,\dots, b_m)$ if $a_i \le b_i$ for all $i \in [m]$. Thus, not only do the $h^*$-polynomials of preorder polytopes unify and establish real-rootedness for the above descent polynomials, but also reveal their deep connections to several other combinatorial models.


\section{\texorpdfstring{Magic positivity for preorder-filter polytopes $Q_\tau(\mathbf{1}, \mathbf{v})$}{Magic positivity for preorder-filter polytopes Q-tau}}\label{sec:magic-cone}

We now generalize the five-step method of Section~\ref{sec:magic-preorder} from $Q_\tau = Q_\tau(\mathbf{1}, \mathbf{0})$ to preorder-filter polytopes $Q_\tau(\mathbf{1}, \mathbf{v})$, proving Theorem~\ref{thm:main-cone} and Corollaries~\ref{cor:cube-augmented} and~\ref{cor:real-rooted}. Throughout this section, we fix a preorder $\tau$ on $[n]$, and write $\mathcal{F}:= \mathcal{F}(\tau)$ for the set of all nonempty order filters of $\tau.$ 

\subsection{Generalizing the previous derivations}
We begin by analyzing the lattice-point enumeration for $tQ_\tau(\mathbf{1}, \mathbf{v}) = Q_\tau(t\mathbf{1}, t\mathbf{v})$ from Proposition~\ref{thm:cone-reciprocity},
\begin{equation}\label{eq:ehr-Q1v}
  \Ehr\big(Q_\tau(\mathbf{1}, \mathbf{v}), t\big) = \sum_{(\mathbf{a}, \mathbf{b}) \in \overline{D(\widehat{G}_\tau)}} \left( \prod_{j=1}^n \binom{t + 1}{a_j} \prod_{J \in \mathcal{F}} \binom{v_J t}{b_J} \right),
\end{equation}
in comparison with the formula~\eqref{eq:ehr-max-binom} for $\Ehr(Q_\tau, t)$.

Since $|\mathbf{a}| + |\mathbf{b}| = n$ for every $(\mathbf{a}, \mathbf{b}) \in \overline{D(\widehat{G}_\tau)}$, substituting $t = \frac{w}{1 - w}$ and multiplying by $(1 - w)^n = \prod_{j=1}^n (1 - w)^{a_j} \prod_{J \in \mathcal{F}} (1 - w)^{b_J}$ produces $\phi_{a_j}(w)$ for each $j \in [n]$, together with a new factor
\begin{equation}\label{eq:phi^0-def}
     \psi_b(w; v) := (1 - w)^b \binom{\frac{v w}{1 - w}}{b}
\end{equation}
  for each auxiliary order filter $J \in \mathcal{F}$. Note that $\phi_0(w) = \phi_1(w) = 1$, whereas $\psi_0(w; v) = 1$ (and $\psi_b(w; v)$ is already nontrivial at $b = 1$). Thus, the magic generating polynomial of $Q_\tau(\mathbf{1},\mathbf{v})$ is
\begin{equation}\label{eq:magic-polynomial-preorder-filter-polytope}
\Mag(Q_\tau(\mathbf{1}, \mathbf{v}), w) = \sum_{(\mathbf{a}, \mathbf{b}) \in \overline{D(\widehat{G}_\tau)}} \left( \prod_{j=1}^n \phi_{a_j}(w)\prod_{J \in \mathcal{F}} \psi_{b_J}(w; v_J) \right).
  \end{equation}

For each nonempty subset $H \subseteq [n]$, let $B_{H,\mathcal{F}} := \widehat{G}_\tau[H\sqcup \mathcal{F}, H^c]$. The following lemma gives a \emph{key expression} of the magic generating polynomial of $Q_\tau(1,\mathbf{v})$, and serves as a generalization of Lemma \ref{lem:C_H-identity}. We will postpone its proof until the end of the next subsection after illustrating its consequences and establishing necessary auxiliary results. 

\begin{lemma}\label{lem:magic-polynomial-T_k}
Let $\mathbf{v} = (v_J)_{J \in \mathcal{F}} \in \mathbb{Z}_{\ge 0}^{\mathcal{F}}$ be any vector of nonnegative integer weights. Then the magic generating polynomial of $Q_\tau(\mathbf{1}, \mathbf{v})$ is given by
\begin{equation}\label{eq:magic-positivity} \Mag(Q_\tau(\mathbf{1}, \mathbf{v}), w) = \sum_{H \subseteq [n]} \sum_{\substack{(\mathbf{k}, \tilde{\mathbf{k}}) \in D(B_{H, \mathcal{F}}) \\ \mathbf{k} \in \mathbb{Z}_{\ge 1}^H}} \left( \prod_{x \in H} T_{k_x}(w) \prod_{J \in \mathcal{F}} S_{\tilde{k}_J}(w; v_J) \right),
  \end{equation}
  where $T_{k}(w)$ is as defined in \eqref{eq:T_k}, $S_0(w; v) := \psi_0(w; v) = 1$, and
 \begin{equation}\label{eq:T^0_k}
     S_{\tilde{k}}(w; v) := \sum_{b=1}^{\tilde{k}} \binom{\tilde{k} - 1}{b - 1} \psi_b(w; v) \text{ for } \tilde{k} \ge 1.
 \end{equation} 
  \end{lemma}
Thus, to show that $Q_\tau(\mathbf{1}, \mathbf{v})$ is magic positive, it suffices to show that both polynomials $T_k(w)$ and $S_{\tilde{k}_J}(w; v_J)$ only have nonnegative coefficients. We already establish in Lemma \ref{lem:T_k-pos} that $T_k(w)$ has only nonnegative coefficients. Thus, it remains to establish this nonnegativity for $S_{\tilde{k}_J}(w; v_J)$. The following lemma addresses this nonnegativity of $S_{\tilde{k}_J}(w; v_J)$ similarly to Lemma \ref{lem:T_k-pos}.

\begin{table}[htbp]
  \centering
  \small
  \renewcommand{\arraystretch}{1.5}
  \begin{tabular}{|c|l|l|}
    \hline
    $\tilde{k}$ & $\psi_{\tilde{k}}(w; v_J)$ & $S_{\tilde{k}}(w; v_J)$ \\
    \hline
    $0$ & $1$ & $1$ \\
    \hline
    $1$ & $v_J w$ & $v_J w$ \\
    \hline
    $2$ & $\frac{v_J}{2}\big((v_J + 1)w^2 - w\big)$ & $\frac{v_J}{2}\big(w + (v_J + 1)w^2\big)$ \\
    \hline
    $3$ & $\frac{v_J}{6}\big((v_J + 1)(v_J + 2)w^3 - (3v_J + 4)w^2 + 2w\big)$ & $\frac{v_J}{6}\big(2w + (3v_J + 2)w^2 + (v_J + 1)(v_J + 2)w^3\big)$ \\
    \hline
    $4$ & $\begin{array}{@{}l@{}} \frac{v_J}{24}\big((v_J + 1)(v_J + 2)(v_J + 3)w^4 \\ \quad - (6v_J^2 + 22v_J + 18)w^3 + (11v_J + 18)w^2 - 6w\big) \end{array}$ & $\begin{array}{@{}l@{}} \frac{v_J}{24}\big(6w + (11v_J + 6)w^2 + (6v_J^2 + 14v_J + 6)w^3 \\ \quad + (v_J + 1)(v_J + 2)(v_J + 3)w^4\big) \end{array}$ \\
    \hline
  \end{tabular}
  \caption{Comparison of $\psi_{\tilde{k}}(w; v_J)$ and $S_{\tilde{k}}(w; v_J)$ for $0 \le \tilde{k} \le 4$.}
  \label{tab:Q0-small}
\end{table}

\begin{lemma}\label{lem:T^0_k-pos}
  We have that \begin{equation}\label{eq:T^0_k-gf}
    \sum_{\tilde{k}=0}^\infty S_{\tilde{k}}(w; v)\, z^{\tilde{k}} = \exp\!\left( v \sum_{r=1}^\infty \big(w + w^2 + \cdots + w^r\big) \frac{z^r}{r} \right).
  \end{equation}
  In particular, for every $\tilde{k} \ge 0$ and $v \ge 0$, $S_{\tilde{k}}(w; v)$ is a polynomial in $w$ (and in $v$) with nonnegative rational coefficients.
\end{lemma}

\begin{proof}
  By the binomial theorem, the generating function for $\psi_b(w; v)$ defined in \eqref{eq:phi^0-def} is given by
  \[\sum_{b=0}^\infty \psi_b(w; v) y^b = \sum_{b=0}^\infty(1 - w)^b \binom{\frac{v w}{1 - w}}{b}y^b = \big(1 + (1 - w)y\big)^{\frac{vw}{1 - w}}.\]
 Using Pascal's identity $\binom{\tilde{k} - 1}{b - 1} = \binom{\tilde{k}}{b} - \binom{\tilde{k} - 1}{b}$ for $\tilde{k}, b \ge 1$ (and noting $\binom{\tilde{k}}{0} - \binom{\tilde{k} - 1}{0} = 0$ for $\tilde{k} \ge 1$), Euler's series transformation gives
  \begin{align*}
    \sum_{\tilde{k}=0}^\infty S_{\tilde{k}}(w; v)\, z^{\tilde{k}}
    &= (1 - z) \sum_{\tilde{k}=0}^\infty \left( \sum_{b=0}^{\tilde{k}} \binom{\tilde{k}}{b} \psi_b(w; v) \right) z^{\tilde{k}} \\
    &= (1 - z) \cdot \frac{1}{1 - z} \left( 1 + \frac{(1 - w)z}{1 - z} \right)^{\frac{v w}{1 - w}}\\
     &= \left( \frac{1 - wz}{1 - z} \right)^{\frac{v w}{1 - w}}\\
     &= \exp\!\left(\frac{vw}{1 - w}\big(\ln(1 - wz) - \ln(1 - z)\big) \right).
  \end{align*}
  Expanding $\ln(1 - wz) - \ln(1 - z) = \sum_{r=1}^\infty (1 - w^r) \frac{z^r}{r}$ yields the exponent
  \[
    \frac{v w}{1 - w} \sum_{r=1}^\infty (1 - w^r) \frac{z^r}{r} = v \sum_{r=1}^\infty \big(w + w^2 + \cdots + w^r\big) \frac{z^r}{r},
  \]
  proving~\eqref{eq:T^0_k-gf}. Since the exponent expands positively, it follows that $S_{\tilde{k}}(w; v)$ has only nonnegative rational coefficients.
\end{proof}

With the preceding lemmas in hand, Theorem~\ref{thm:main-cone}, Corollary~\ref{cor:real-rooted}, and Corollary~\ref{cor:cube-augmented} are simply their direct consequences.

\begin{proof}[Proof of Theorem~\ref{thm:main-cone}] The theorem follows directly from combining Lemma \ref{lem:magic-polynomial-T_k}, Lemma \ref{lem:T_k-pos}, and Lemma \ref{lem:T^0_k-pos}.
\end{proof}

\begin{proof}[Proof of Corollary~\ref{cor:real-rooted}]
    The corollary follows from Theorem~\ref{thm:main-cone} and Lemma~\ref{lem:branden}.
\end{proof}

\begin{proof}[Proof of Corollary~\ref{cor:cube-augmented}]
    Let $\tau$ be the antichain preorder on $[n]$, i,e., the preorder $\tau$ is defined by $k \prec_\tau k$ for all $k \in [n]$. Then, $Q_\tau = [0, 1]^n$ is the unit cube, and \emph{every} nonempty subset $I \subseteq [n]$ is an order filter of $\tau$. Thus, Theorem~\ref{thm:main-cone} and Corollary \ref{cor:real-rooted} establish the magic positivity, real-rootedness, and unimodality for the preorder-filter polytopes 
    \[Q_\tau(\mathbf{1},\mathbf{v}) = [0,1]^n + \sum_{J \in \mathcal{F}}v_J\Delta^0_J\] for all $\mathbf{v} \in \mathbb{Z}^{\mathcal{F}}_{\ge 0}$. For every bipartite graph $G. (L\sqcup R, E)$ and $\mathbf{y} \in \mathbb{Z}^{|R|}_{\ge 0}$, the \emph{cube-augmented polytope} $P_G(\mathbf{y}) + [0,1]^n$ is obtained from $Q_\tau(\mathbf{1},\mathbf{v})$ by a specialization of the vector $\mathbf{v}$. Thus, the desired properties for $P_G(\mathbf{y}) + [0,1]^n$ also follow.
\end{proof}

\begin{remark}
It is not difficult to show using Lemma~\ref{lem:magic-polynomial-T_k} that for every $\mathbf{y} = (y_1, \dots, y_m) \in \mathbb{Z}_{\ge 0}^m$, the magic generating polynomial of the cube-augmented polytope $P_G(\mathbf{y}) + [0, 1]^n$ is given by
  \[
    \Mag(P_G(\mathbf{y}) + [0, 1]^n, w) = \sum_{\mathbf{k} \in D(G)} \prod_{i=1}^m S_{k_i}(w; y_i).
  \]    
\end{remark}

Recall that specializing $\tau$ to be the chain $1 \preceq_\tau 2 \preceq_\tau \cdots \preceq_\tau n$ and setting $\mathbf{v} =\mathbf{0}$ recover the Pitman--Stanley polytopes $\Pi_n(\mathbf{u})$ defined in~\eqref{eq:Pitman-Stanley-polytopes}. Thus, we obtain the following properties of $\Pi_n(\mathbf{u})$, which are also established in~\cite{AvilaFerroniMorales2026} recently by Avila, Ferroni, and Morales.
 \begin{corollary}\label{cor:Pitman-Stanley-magic-positivity}
     For every $\mathbf{u} \in \mathbb{Z}^n_{\ge 1}$, the Pitman-Stanley polytopes $\Pi_n(\boldsymbol{u})$ are magic positive and its $h^*$-polynomials is real-rooted with log-concave and unimodal coefficients.
 \end{corollary}

 Lastly, we address the $h^*$-polynomials of the polytopes $R_\tau := Q_\tau +\Delta^0_{[n]}$ introduced in~\cite{AC26}. 

\begin{corollary}\label{cor:reflexive-preorder-filter-polytope} Let $\tau$ be a preorder on $[n].$ Then, the polytope
    $R_\tau := Q_\tau + \Delta_{[n]}^0$ is magic positive and its $h^*$-polynomial $h^*(R_\tau, t)$ is a real-rooted palindromic polynomial of degree $n$ that is also $\gamma$-positive, i.e, $h^*(R_\tau, t) = \sum^{\lfloor n/2 \rfloor}_{i = 0}\gamma_i t^{i}(1+t)^{n-2i}$ for some nonnegative real number $\gamma_i$, $0 \le i \le \lfloor n/2 \rfloor$.
\end{corollary}
\begin{proof}
  In~\cite[Section~6]{AC26}, Athanasiadis and Chapoton showed that $R_\tau := Q_\tau + \Delta_{[n]}^0$ is a reflexive polytope. Since $\dim(R_\tau) = \dim(Q_\tau) = n$, the reflexivity implies that $h^*(R_\tau,t)$ is a palindromic polynomial of degree $n$~\cite{Hibi1992}. Because $R_\tau$ is a preorder-filter polytope, Theorem~\ref{thm:main-cone} and Corollary~\ref{cor:real-rooted} also imply that $R_\tau$ is magic positive and that $h^*(R_\tau, t)$ is real-rooted. The real-rootedness and palindromicity in turn imply the $\gamma$-positivity (see, for example, ~\cite[Section 2]{OhsugiTsuchiya2021}).
\end{proof}

Note that since the $\gamma$-positivity is an implication of real-rootedness and palindromicity, every preorder-filter polytope whose $h^*$-polynomial is palindromic is in fact $\gamma$-positive.

\subsection{Proving the key expression}

We now establish a series of auxiliary lemmas to prove Lemma~\ref{lem:magic-polynomial-T_k}. Since our approach closely parallels the proof of magic positivity for preorder polytopes, the reader is encouraged to compare the derivations here with those presented in Section~\ref{sec:magic-preorder}.

Let 
\begin{equation}\label{eq:N_H-F-def}
    N_{{H, \mathcal{F}}}(\mathbf{d}, \mathbf{b}) := \{(\mathbf{a}, \mathbf{b}) \in \overline{D(\widehat{G}_\tau)} : H(\mathbf{a}) = H \text{ and } \boldsymbol{\delta}(\mathbf{a}) = \mathbf{d}\}.
\end{equation}
Rewriting the magic polynomial in \eqref{eq:magic-polynomial-preorder-filter-polytope} by grouping $(\mathbf{a}, \mathbf{b}) \in \overline{D(\widehat{G}_\tau)}$ according to $N_{{H, \mathcal{F}}}(\mathbf{d}, \mathbf{b})$ gives
\begin{equation}\label{eq:magic-polnomia-N_H_F}
    \Mag(Q_\tau(\mathbf{1}, \mathbf{v}), w) = 1+ \sum_{\emptyset\neq H \subseteq [n]} \sum_{\substack{\mathbf{d} \in \mathbb{Z}_{\ge 1}^H \\ \mathbf{b} \in \mathbb{Z}_{\ge 0}^{\mathcal{F}(\tau)}}} N_{H, \mathcal{F}}(\mathbf{d}, \mathbf{b}) \left( \prod_{x \in H} \phi_{d_x + 1}(w) \prod_{J \in \mathcal{F}(\tau)} \psi_{b_J}(w; v_J) \right).
\end{equation}


The next lemma generalizes Lemma \ref{lem:N_H-interpretation}, and can be proved in the same fashion as in the proof of Lemma \ref{lem:N_H-interpretation}. To state it, we first define, for each nonempty subset $H \subseteq [n]$, the bipartite graph $B_{H,\mathcal{F}}$ obtained by adjoining the left vertices $\ell_J$ for all $J \in \mathcal{F}$ to the induced subgraph $G_\tau[H,H^c]$ 

\begin{lemma}\label{lem:heavy-support-filter}
  For every subset $H \subseteq [n]$, the map $(\mathbf{a}, \mathbf{b}) \mapsto (\boldsymbol{\delta}(\mathbf{a}), \mathbf{d}(\mathbf{a}), \mathbf{b})$ defines a bijection from 
    $\big\{(\mathbf{a}, \mathbf{b}) \in \overline{D(\widehat{G}_\tau)} : H(\mathbf{a}) = H\big\}$ to  $\overline{D(B_{H, \mathcal{F}}^{+})} \cap \big(\{0, 1\}^{H^c} \times \mathbb{Z}_{\ge 1}^H \times \mathbb{Z}_{\ge 0}^{\mathcal{F}}\big).$ Consequently, 
    \begin{equation}\label{eq:N_H-F-interpretation}
  N_{H, \mathcal{F}}(\mathbf{d}, \mathbf{b}) := \#\left\{ \boldsymbol{\delta} \in \{0, 1\}^{H^c} : (\boldsymbol{\delta}, \mathbf{d}, \mathbf{b}) \in \overline{D(B_{H, \mathcal{F}}^{\mathrm{+}})} \right\}.
\end{equation}
\end{lemma}

\begin{proof}
  Clearly $(\mathbf{a}, \mathbf{b}) \mapsto (\boldsymbol{\delta}, \mathbf{d}, \mathbf{b})$ is a bijection from $\{(\mathbf{a}, \mathbf{b}) \in \mathbb{Z}_{\ge 0}^n \times \mathbb{Z}_{\ge 0}^{\mathcal{F}} : H(\mathbf{a}) = H\}$ onto $\{0, 1\}^{H^c} \times \mathbb{Z}_{\ge 1}^H \times \mathbb{Z}_{\ge 0}^{\mathcal{F}}$, with $|\mathbf{a}| + |\mathbf{b}| = n$ if and only if $|\boldsymbol{\delta}| + |\mathbf{d}| + |\mathbf{b}| = n - |H| = |H^c|$. Write the vertices of $B_{H, \mathcal{F}}^{+}$ as $(\{\ell'_y : y \in H^c\} \sqcup \{\ell_x : x \in H\} \sqcup \{\ell_J : J \in \mathcal{F}\}) \sqcup \{r_y : y \in H^c\}$.

  \medskip
  \noindent\emph{($\Longrightarrow$):} Let $(\mathbf{a}, \mathbf{b}) \in \overline{D(\widehat{G}_\tau)}$ with $H(\mathbf{a}) = H$, and choose a $\widehat{G}_\tau$-draconian graph $T$ as in Lemma~\ref{lem:cone-aug-draconian}, so $\deg_T(r_z) = 1$ for all $z \in [n]$ and $(\ell_z, r_z) \in E(T)$ whenever $a_z \ge 1$. For each $x \in H$, since $a_x \ge 2$, $(\ell_x, r_x)$ is the unique edge of $T$ incident to $r_x$ (so in particular no $\ell_F$ is adjacent to $r_x$ in $T$); for each $y \in H^c$, since $a_y = \delta_y \in \{0, 1\}$, $\ell_y$ is either isolated ($\delta_y = 0$) or incident solely to $(\ell_y, r_y)$ ($\delta_y = 1$). Deleting $\{r_x : x \in H\}$ (which removes only $\{(\ell_x, r_x) : x \in H\}$), replacing $(\ell_y, r_y)$ with $(\ell'_y, r_y)$ whenever $\delta_y = 1$, and deleting $\{\ell_y : y \in H^c\}$ yields a $B_{H, \mathcal{F}}^{+}$-draconian graph $T_H$ with left degrees $(\boldsymbol{\delta}, \mathbf{d}, \mathbf{b})$, so $(\boldsymbol{\delta}, \mathbf{d}, \mathbf{b}) \in \overline{D(B_{H, \mathcal{F}}^{+})}$ by Lemma~\ref{lem:G-draconian-graph-sequence}.

  \medskip
  \noindent\emph{($\Longleftarrow$):} Conversely, let $T_H$ be a $B_{H, \mathcal{F}}^{+}$-draconian graph realizing $(\boldsymbol{\delta}, \mathbf{d}, \mathbf{b}) \in \overline{D(B_{H, \mathcal{F}}^{+})} \cap \big(\{0, 1\}^{H^c} \times \mathbb{Z}_{\ge 1}^H \times \mathbb{Z}_{\ge 0}^{\mathcal{F}}\big)$ (Lemma~\ref{lem:G-draconian-graph-sequence}), so $|\boldsymbol{\delta}| + |\mathbf{d}| + |\mathbf{b}| = |H^c|$ and $\deg_{T_H}(r_y) = 1$ for all $y \in H^c$. Since $\ell'_y$ is adjacent only to $r_y$ in $B_{H, \mathcal{F}}^{+}$, reversing the surgery above---restoring $\{r_x : x \in H\}$ with edges $\{(\ell_x, r_x) : x \in H\}$, replacing each $(\ell'_y, r_y) \in E(T_H)$ by $(\ell_y, r_y)$, and deleting $\{\ell'_y : y \in H^c\}$---produces a $\widehat{G}_\tau$-draconian graph $T$ with left degrees $(\mathbf{a}, \mathbf{b})$ and $|\mathbf{a}| + |\mathbf{b}| = n$, whence $(\mathbf{a}, \mathbf{b}) \in \overline{D(\widehat{G}_\tau)}$.
\end{proof}

\begin{lemma}\label{lem:N_H_F-formula}
Let $H \subseteq [n]$ and write elements of $D(B_{H, \mathcal{F}})$ as $(\mathbf{k}, \tilde{\mathbf{k}}) \in \mathbb{Z}_{\ge 0}^H \times \mathbb{Z}_{\ge 0}^{\mathcal{F}}$. Then, for every $\mathbf{d} = (d_x)_{x \in H} \in \mathbb{Z}_{\ge 1}^H$ and every $\mathbf{b} = (b_J)_{J \in \mathcal{F}} \in \mathbb{Z}_{\ge 0}^{\mathcal{F}}$,
    \begin{align}
      N_{H, \mathcal{F}}(\mathbf{d}, \mathbf{b})
      &= \sum_{\substack{(\mathbf{k}, \tilde{\mathbf{k}}) \in D(B_{H, \mathcal{F}}) \\ \mathbf{k} \ge \mathbf{d},\ \tilde{\mathbf{k}} \ge \mathbf{b} \\ \operatorname{supp}(\tilde{\mathbf{k}}) = \operatorname{supp}(\mathbf{b})}}
         \left(\prod_{x \in H} \binom{k_x - 1}{d_x - 1}\prod_{\substack{J \in \mathcal{F} \\ b_J \ge 1}} \binom{\tilde{k}_J - 1}{b_J - 1}\right),
         \label{eq:N-B-mixed-explicit}
    \end{align}
        where $\operatorname{supp}(\mathbf{b}) := \{J \in \mathcal{F} : b_J \ge 1\}$, $\operatorname{supp}(\tilde{\mathbf{k}}) := \{J \in \mathcal{F} : \tilde{k}_J \ge 1\}$.
\end{lemma}

\begin{proof} For $\mathbf{d} \in \mathbb{Z}_{\ge 0}^H$ and $\mathbf{b}\in \mathbb{Z}_{\ge 0}^{\mathcal{F}}$, define $\tilde{N}_{H,\mathcal{F}}(\mathbf{d}, \mathbf{b}):=\#\left\{ \boldsymbol{\delta} \in \{0, 1\}^{H^c} : (\boldsymbol{\delta}, \mathbf{d}, \mathbf{b}) \in \overline{D(B_{H, \mathcal{F}}^{\mathrm{+}})} \right\},$ so that, by Lemma \ref{lem:heavy-support-filter}, we have $\tilde{N}_{H,\mathcal{F}}(\mathbf{d}, \mathbf{b}) = N_{H,\mathcal{F}}(\mathbf{d}, \mathbf{b})$ when $\mathbf{d}\in \mathbb{Z}_{\ge 1}^H$. Applying~\eqref{eq:two-expansions-PB} from the proof of Lemma~\ref{lem:counting-N_H} to $B_{H, \mathcal{F}}$ in the polynomial ring $\mathbb{Q}[y_x, z_J : x \in H,\, J \in \mathcal{F}]$ gives
\begin{align}\label{eq:two-expansions-mixed}     \sum_{\substack{\mathbf{d} \in \mathbb{Z}_{\ge 0}^H \\ \mathbf{b} \in \mathbb{Z}_{\ge 0}^{\mathcal{F}}}}\tilde{N}_{H,\mathcal{F}}(\mathbf{d}, \mathbf{b})
      \left(\prod_{x \in H} \binom{y_x}{d_x}\prod_{J \in \mathcal{F}} \binom{z_J}{b_J}\right) = \sum_{(\mathbf{k}, \tilde{\mathbf{k}}) \in D(B_{H, \mathcal{F}})}
      \prod_{x \in H} \binom{y_x + k_x - 1}{k_x}\prod_{J \in \mathcal{F}} \binom{z_J + \tilde{k}_J - 1}{\tilde{k}_J}.
  \end{align}
For integers $m, c \ge 0$, let \begin{equation}\label{eq:kappa-def}
      \kappa(m, c) :=
      \begin{cases}
        1 & \text{if } m = c = 0, \\[4pt]
        \displaystyle\binom{m - 1}{c - 1} & \text{if } 1 \le c \le m, \\[8pt]
        0 & \text{otherwise.}
      \end{cases}
    \end{equation} 
 Then, the piecewise Chu--Vandermonde identity~\eqref{eq:chu-vandermonde-piece} from Lemma~\ref{lem:counting-N_H} takes the uniform form
  \[
    \binom{w + m - 1}{m} = \sum_{c = 0}^{m} \kappa(m, c) \binom{w}{c}
    \qquad \text{for every indeterminate } w \text{ and integer } m \ge 0.
  \]
  Note in particular that $\kappa(m, 0) = 0$ whenever $m \ge 1$, whereas $\kappa(0, 0) = 1$. Substituting this identity into each factor on the right-hand side of~\eqref{eq:two-expansions-mixed} and reordering the sums yields
  \begin{equation}\label{eq:kappa}
  \sum_{(\mathbf{k}, \tilde{\mathbf{k}}) \in D(B_{H, \mathcal{F}})}
      \left[
          \sum_{\mathbf{d} \in \mathbb{Z}_{\ge 0}^H}\prod_{x \in H} \kappa(k_x, d_x)\binom{y_x}{d_x}
          \right]\left[\sum_{\mathbf{b} \in \mathbb{Z}_{\ge 0}^{\mathcal{F}}}\prod_{J \in \mathcal{F}} \kappa(\tilde{k}_J, b_J)\binom{z_J}{b_J}
      \right].
  \end{equation}
 By expanding the product, we obtain
  \[
    \sum_{\substack{\mathbf{d} \in \mathbb{Z}_{\ge 0}^H \\ \mathbf{b} \in \mathbb{Z}_{\ge 0}^{\mathcal{F}}}}
      \left[
        \sum_{(\mathbf{k}, \tilde{\mathbf{k}}) \in D(B_{H, \mathcal{F}})}
          \left(\prod_{x \in H} \kappa(k_x, d_x)\prod_{J \in \mathcal{F}} \kappa(\tilde{k}_J, b_J)\right)
      \right]
      \left(\prod_{x \in H} \binom{y_x}{d_x}\prod_{J \in \mathcal{F}} \binom{z_J}{b_J}\right).
  \]
  Because the products $\left(\prod_{x \in H} \binom{y_x}{d_x}\right)\left(\prod_{J \in \mathcal{F}} \binom{z_J}{b_J}\right)$ form a $\mathbb{Q}$-basis of $\mathbb{Q}[y_x, z_J : x \in H,\, J \in \mathcal{F}]$ (see~\cite[Proposition~XI.1.12]{CC97}), equating coefficients in~\eqref{eq:two-expansions-mixed} for any $\mathbf{d} \in \mathbb{Z}_{\ge 1}^H$ and $\mathbf{b} \in \mathbb{Z}_{\ge 0}^{\mathcal{F}}$ gives
  \[
 N_{H, \mathcal{F}}(\mathbf{d}, \mathbf{b}) = \tilde{N}_{H,\mathcal{F}}(\mathbf{d}, \mathbf{b}) =\sum_{(\mathbf{k}, \tilde{\mathbf{k}}) \in D(B_{H, \mathcal{F}})}
        \left(\prod_{x \in H} \kappa(k_x, d_x)\prod_{J \in \mathcal{F}} \kappa(\tilde{k}_J, b_J)\right).
  \]
  Since $d_x \ge 1$ for every $x \in H$, we have $\kappa(k_x, d_x) = \binom{k_x - 1}{d_x - 1}$ when $k_x \ge d_x$ and $\kappa(k_x, d_x) = 0$ when $k_x < d_x$, it follows that
 \begin{equation} \label{eq:N-B-mixed-kappa}
      N_{H, \mathcal{F}}(\mathbf{d}, \mathbf{b})
      = \sum_{\substack{(\mathbf{k}, \tilde{\mathbf{k}}) \in D(B_{H, \mathcal{F}}) \\ \mathbf{k} \ge \mathbf{d}}}
         \left(\prod_{x \in H} \binom{k_x - 1}{d_x - 1}\prod_{J \in \mathcal{F}} \kappa(\tilde{k}_J, b_J)\right)
 \end{equation} 
 Moreover, for each $J \in \mathcal{F}$, we have $\kappa(\tilde{k}_J, 0) \neq 0 \iff \tilde{k}_F = 0$ (with value~$1$), and $\kappa(\tilde{k}_J, b_J) \neq 0 \iff \tilde{k}_J \ge b_J \ge 1$ (with value $\binom{\tilde{k}_J - 1}{b_J - 1}$). Combining both cases gives $\prod_{J \in \mathcal{F}} \kappa(\tilde{k}_J, b_J) \neq 0 \iff \tilde{\mathbf{k}} \ge \mathbf{b}$ and $\operatorname{supp}(\tilde{\mathbf{k}}) = \operatorname{supp}(\mathbf{b})$, proving~\eqref{eq:N-B-mixed-explicit}.
\end{proof}

\begin{lemma}\label{lem:N_H-F-simplification}
    Let $H$ be a subset of $[n]$. for any sequences $\{\alpha_x(d)\}_{x \in H}$ and $\{\beta_J(b)\}_{J \in \mathcal{F}}$ of functions defined on $\mathbb{Z}_{\ge 0}$,
    \begin{equation}\label{eq:mixed-resummation}
      \sum_{\substack{\mathbf{d} \in \mathbb{Z}_{\ge 1}^H \\ \mathbf{b} \in \mathbb{Z}_{\ge 0}^{\mathcal{F}}}}
        N_{H, \mathcal{F}}(\mathbf{d}, \mathbf{b})
        \left(\prod_{x \in H} \alpha_x(d_x)\prod_{J \in \mathcal{F}} \beta_J(b_J)\right)
      = \sum_{\substack{(\mathbf{k}, \tilde{\mathbf{k}}) \in D(B_{H, \mathcal{F}}) \\ \mathbf{k} \in\mathbb{Z}_{\ge 1}^H}}
        \left(\prod_{x \in H} \widetilde{\alpha}_x(k_x)\prod_{J \in \mathcal{F}} \widetilde{\beta}_J(\tilde{k}_J)\right),
    \end{equation}
    where $\widetilde{\alpha}_x(k) := \sum_{d=1}^k \binom{k - 1}{d - 1}\alpha_x(d)$ for $k \ge 1$, and
    \begin{equation}\label{eq:tilde-beta-def} \widetilde{\beta}_J(\tilde{k}) :=
      \begin{cases}
        \beta_J(0) & \text{if } \tilde{k} = 0, \\[6pt]
        \displaystyle\sum_{b = 1}^{\tilde{k}} \binom{\tilde{k} - 1}{b - 1} \beta_J(b) & \text{if } \tilde{k} \ge 1.
      \end{cases}
    \end{equation}
\end{lemma}
\begin{proof}
    Replacing $\binom{y_x}{d_x}$ with $\alpha_x(d_x)$ and replacing $\binom{z_J}{b_J}$ with $\beta_J(b_J)$ in the proof of Lemma \ref{lem:N_H_F-formula}, we see from \eqref{eq:kappa} and \eqref{eq:two-expansions-mixed} for $\mathbf{d} \in \mathbb{Z}_{\ge 1}^H$ that 
    \begin{equation}\label{eq:kappa-general}
  \sum_{(\mathbf{k}, \tilde{\mathbf{k}}) \in D(B_{H, \mathcal{F}})}
      \left[
          \sum_{\mathbf{d} \in \mathbb{Z}_{\ge 1}^H}\prod_{x \in H} \kappa(k_x, d_x)\alpha_x(d_x)
          \right]\left[\sum_{\mathbf{b} \in \mathbb{Z}_{\ge 0}^{\mathcal{F}}}\prod_{J \in \mathcal{F}} \kappa(\tilde{k}_J, b_J)\beta_J(b_J)
      \right]
  \end{equation}
is equal to
\[\sum_{\substack{\mathbf{d} \in \mathbb{Z}_{\ge 1}^H \\ \mathbf{b} \in \mathbb{Z}_{\ge 0}^{\mathcal{F}}}}
        N_{H, \mathcal{F}}(\mathbf{d}, \mathbf{b})
        \left(\prod_{x \in H} \alpha_x(d_x)\prod_{J \in \mathcal{F}} \beta_J(b_J)\right).\]
The expression on the right of \eqref{eq:mixed-resummation} is precisely \eqref{eq:kappa-general}, since $\mathbf{d} \in \mathbb{Z}_{\ge 1}^H$ forces $\mathbf{k} \in \mathbb{Z}_{\ge 1}^H$.
\end{proof}

We are now ready to give a proof of Lemma \ref{lem:magic-polynomial-T_k}.
\begin{proof}[Proof of Lemma \ref{lem:magic-polynomial-T_k}]
Let $H\subseteq [n]$ be nonempty. Setting $\alpha_x(d_x) = \phi_{d_x + 1}(w)$ and $\beta_J(b_J) := \psi_{b_J}(w; v_J)$ in Lemma \ref{lem:N_H-F-simplification}, we have that $\widetilde{\alpha}_x(k_x) = T_{k_x}(w)$ as in Lemma~\ref{lem:C_H-identity} and $\widetilde{\beta}_J(\tilde{k}_J) = S_{\tilde{k}_J}(w;v_J)$ as in Lemma \ref{lem:magic-polynomial-T_k}.
Lemma \ref{lem:magic-polynomial-T_k} then immediately follows after applying Lemma~\ref{lem:N_H-F-simplification} to \eqref{eq:magic-polnomia-N_H_F}.
\end{proof}

\section{Further questions}\label{sec:open}

We conclude with the following conjectures and open problem motivated by our results.

First, extensive computational experiments indicate that magic positivity holds for a more general class of Mikowski sums of simplices, provided they contain $\mathbf{1} = (1, 1, \dots, 1)$.

\begin{conjecture}[Magic positivity for $P_G$ containing $\mathbf{1}$]\label{conj:general-PG}
  Let $G$ be any bipartite graph on $m$ left vertices such that $\mathbf{1} \in P_G$. Then for all integers $y_1, \dots, y_m \ge 1$, the polytope $P_G(y_1, \dots, y_m)$ is magic positive, and hence $h^*$-polynomial is real-rooted.
\end{conjecture}

\begin{remark}\label{rem:simplex-not-magic}
  The hypothesis $\mathbf{1} \in P_G$ in Conjecture~\ref{conj:general-PG} (as well as the condition $u_j \ge 1$ when extending Theorem~\ref{thm:main-cone} to $Q(\mathbf{u}, \mathbf{v})$) is essential. Indeed, consider the standard $n$-dimensional simplex $\Delta_{[n]}^0 \subset \mathbb{R}^n$ for $n \ge 2$, which satisfies $\sum_{j=1}^n x_j \le 1 < n$ and thus does not contain $\mathbf{1}$. Since $\Ehr(\Delta_{[n]}^0, t) = \binom{t + n}{n}$, its magic generating polynomial is
  \[
    \Mag({\Delta_{[n]}^0}, w) = (1 - w)^n \binom{\frac{w}{1 - w} + n}{n} = \frac{1}{n!} \prod_{r=1}^n \big(r - (r - 1)w\big) = \prod_{r=2}^n \left(1 - \frac{r - 1}{r} w\right).
  \]
  For every $n \ge 2$, the coefficients of $\Mag({\Delta_{[n]}^0}, w)$ strictly alternate in sign up to degree $n - 1$ (in particular, $c_1 = -\sum_{r=2}^n \frac{r - 1}{r} < 0$). Thus, $\Delta_{[n]}^0$ is \emph{never} magic positive for $n \ge 2$.
\end{remark}

Second, even when $\mathbf{1} \notin P$ or when magic positivity fails, computational evidence suggests that real-rootedness of $h^*(P, t)$ continue to hold for all integral polymatroids.

\begin{conjecture}[Real-rootedness of $h^*$-polynomials of integral polymatroids]\label{conj:general-polymatroid-real-roots}
  For every integral polymatroid $P \subset \mathbb{R}^n$, the $h^*$-polynomial $h^*(P, t)$ has only real roots.
\end{conjecture}

Finally, while Theorem~\ref{thm:main-cone} establishes nonnegativity of the magic coefficients $c_i$ of $Q_\tau$ (and more generally of $Q(\mathbf{1}, \mathbf{v}))$ via exponential generating functions, one would like a direct, natural combinatorial interpretation of these coefficients. For the Pitman--Stanley polytope $\Pi_n$ (the linear chain case), Avila, Ferroni, and Morales~\cite{AvilaFerroniMorales2026} recently gave an elegant combinatorial interpretation of $n!\, c_i$ in terms of ``lucky'' statistics on parking functions.

\begin{problem}\label{prob:comb-magic}
  Find a direct, natural combinatorial interpretation for the nonnegative integers $n!\, c_i$ ($0 \le i \le n$) in the magic expansion $\Ehr(Q_\tau, t) = \sum_{i=0}^n c_i\, t^i (1 + t)^{n - i}$---for instance, as the enumerator of a natural statistic on a subset of the $\tau$-parking words $\mathcal{W}_\tau$--- and extend this interpretation to preorder-filter polytopes $Q(\mathbf{1}, \mathbf{v})$ and cube-augmented polytopes $P_G + [0, 1]^n$.
\end{problem}


\bibliographystyle{abbrv}
\bibliography{BibContainer}

\section*{AI Disclosure}
The author utilized Gemini (Carbon) to polish the language and enhance the exposition throughout this manuscript. The AI model was also employed to identify the author's derivations with the existing literature, ensuring proper attribution to classical results. These include the Chu–Vandermonde identity~\eqref{eq:chu-vandermonde-piece} and Euler's series transformation in the proof of Lemma~\ref{lem:T_k-pos}. Additionally, Gemini (Carbon) assisted in gathering computational evidence regarding strong log-concavity, which motivated the formulation of Conjectures~\ref{conj:general-PG} and~\ref{conj:general-polymatroid-real-roots}. All mathematical results, proofs, and other core materials presented in this work remain solely the author's own.

\end{document}